\documentclass[11pt,a4paper]{article}
\usepackage[T1]{fontenc}
\usepackage{lmodern}
\usepackage[margin=29mm]{geometry}
\usepackage{amsmath,amssymb,amsthm,mathtools}
\usepackage{mathrsfs}
\usepackage{microtype}
\usepackage{enumitem}
\usepackage{needspace}
\usepackage{tikz}
\usepackage[hidelinks]{hyperref}
\usepackage{bookmark}
\hypersetup{pdftitle={Planted measures and planar Ising interfaces},pdfsubject={Reconstruction, random-field scaling limits, and quenched singularity}}
\newcommand{\arxivref}[1]{\href{https://arxiv.org/abs/#1}{\mbox{arXiv:#1}}}
\newcommand{\doiref}[1]{\href{https://doi.org/#1}{\mbox{doi:#1}}}
\numberwithin{equation}{section}
\newtheorem{theorem}{Theorem}[section]
\newtheorem{proposition}[theorem]{Proposition}
\newtheorem{lemma}[theorem]{Lemma}
\newtheorem{corollary}[theorem]{Corollary}
\newtheorem{claim}[theorem]{Claim}
\newtheorem{definition}[theorem]{Definition}
\theoremstyle{remark}
\newtheorem{remark}[theorem]{Remark}
\DeclareMathOperator{\Law}{Law}
\DeclareMathOperator{\Var}{Var}

\DeclareMathOperator{\dist}{dist}
\DeclareMathOperator{\supp}{supp}
\DeclareMathOperator{\CR}{CR}
\DeclareMathOperator{\Int}{Int}
\DeclareMathOperator{\Out}{Out}
\DeclareMathOperator{\id}{id}
\DeclareMathOperator{\diam}{diam}
\newcommand{\E}{\mathbb E}
\newcommand{\Pp}{\mathbb P}
\newcommand{\R}{\mathbb R}
\newcommand{\Z}{\mathbb Z}
\newcommand{\1}{\mathbf 1}
\newcommand{\cH}{\mathcal H}
\newcommand{\cW}{\mathcal W}
\newcommand{\cX}{\mathcal X}
\newcommand{\cD}{\mathcal D}

\setlist[enumerate]{itemsep=3pt,topsep=5pt}
\title{Planted measures and planar Ising interfaces\\[4pt]
\large Reconstruction, random-field limits, and quenched singularity}
\author{Fenglin Huang\thanks{Peking University} \qquad\qquad Aoteng Xia\thanks{Central South University}}
\date{\today}
\begin{document}
\maketitle

\begin{abstract}
We couple pure critical Ising spins to an external field whose law
is a partition-function tilt of Gaussian disorder. Given the field,
the spins follow the random-field Ising model (RFIM). Given the spins,
the field is a spin-dependent shift of independent Gaussian noise.

Using the conditional spin law, we show that the planar critical
Ising magnetization field determines the full nested ensemble of spin
interfaces, answering a question of Cahen, Garban, and Sep\'ulveda~\cite{CGS},
who proved the converse. The pure Ising spin marginal then allows us
to identify the joint quenched scaling limit of the magnetization
field and the nested spin interfaces in the RFIM. Finally, the Gaussian shift representation gives a new proof of
quenched singularity for the outermost loops, a result first proved
by Huang, Papon, and Xia~\cite{HPX}.
\end{abstract}

\section{Introduction}
\label{sec:framework}

The Ising model was introduced to describe ferromagnetism and has
become a basic model for studying phase transitions. We consider the
planar Ising model at inverse temperature \(\beta\),
in the presence of an external field.

Let \(D\) be a bounded Jordan domain and let \(D_a\) be a square-lattice
approximation of mesh \(a\). Write \(u\sim v\) for nearest neighbours
and \(\partial D_a\) for the sites outside \(D_a\) with a neighbour in
\(D_a\). Fix boundary spins \(\xi\in\{-1,1\}^{\partial D_a}\).
For an external field \(h=(h_x)_{x\in D_a}\), the Hamiltonian of
\(\sigma\in\{-1,1\}^{D_a}\) is
\[
 H_a^{\xi,h}(\sigma)
 =-\left (
   \beta\sum_{\substack{\{u,v\}\subset D_a\\u\sim v}}\sigma_u\sigma_v
   +\beta\sum_{\substack{u\in D_a,\ v\in\partial D_a\\u\sim v}}
       \sigma_u\xi_v
   +\sum_{x\in D_a}h_x\sigma_x
 \right).
\]
The corresponding Ising measure is
\[
 \mu_a^{\xi,h}(\sigma)
 =\frac{\exp\{-H_a^{\xi,h}(\sigma)\}}{Z_a^\xi(h)},
 \qquad
 Z_a^\xi(h)
 =\sum_{\sigma'\in\{-1,1\}^{D_a}}\exp\{-H_a^{\xi,h}(\sigma')\}.
\]
Taking \(h=0\) gives the pure Ising law \(\mu_a^\xi=\mu_a^{\xi,0}\).

Impurities in a magnet can create local biases that favour one spin
orientation. The random-field Ising model (RFIM) represents such
biases by a random external field. We use Gaussian disorder and allow
the field strength to vary from site to site. Let \(\mathbb P\) be
the law of independent standard Gaussian variables
\(y=(y_x)_{x\in D_a}\), and set \(h_x=t_xy_x\) for a deterministic
profile \(t=(t_x)_{x\in D_a}\). The joint law of the disorder \(y\)
and the spins is
\[
 \mathbb Q_a^\xi=\mathbb P\otimes\mu_a^{\xi,ty},
 \qquad
 \mathbb Q_a^\xi(dy,d\sigma)
 =\mathbb P(dy)\,\mu_a^{\xi,ty}(d\sigma).
\]

\subsection{Gaussian planting}
\label{sec:planting}

Averaging the quenched spin law over the disorder gives
\[
 \mathbb Q_a^\xi(\sigma=\tau)
 =\mu_a^\xi(\tau)
   \int \frac{Z_a^\xi(0)}{Z_a^\xi(ty)}
   \exp\left\{\sum_{x\in D_a}t_xy_x\tau_x\right\}\mathbb P(dy).
\]
The random partition function sits inside the Gaussian integral.
A natural idea is to tilt \(\mathbb Q_a^\xi\) by the partition
function itself, so that this factor cancels. We define the
\emph{planted law} \(\widehat{\mathbb Q}_a^\xi\) by
\begin{equation}\label{eq:normalized-partition}
 \frac{d\widehat{\mathbb Q}_a^\xi}{d\mathbb Q_a^\xi}(y,\sigma)
 =\widehat Z_a^\xi(y)
 :=\frac{Z_a^\xi(ty)}{Z_a^\xi(0)}
   \exp\left\{-\frac12\sum_{x\in D_a}t_x^2\right\}.
\end{equation}
Substituting the Gibbs weight gives
\[
 \widehat{\mathbb Q}_a^\xi(dy,d\sigma)
 =\mu_a^\xi(d\sigma)
   \exp\left\{\sum_{x\in D_a}t_xy_x\sigma_x
              -\frac12\sum_{x\in D_a}t_x^2\right\}\mathbb P(dy).
\]

The planted law \(\widehat{\mathbb Q}_a^\xi\) has the following
marginals and conditional distributions.
\begin{itemize}
 \item \textbf{Spin marginal.}
 For each fixed \(\sigma\), the Gaussian exponential integrates to one
 against \(\mathbb P\), since \(\sigma_x^2=1\). This verifies that
 \(\widehat{\mathbb Q}_a^\xi\) is a probability measure and that its spin
 marginal is the pure Ising law \(\mu_a^\xi\).

 \item \textbf{Conditional spin law.}
 The tilt depends only on \(y\) and cancels upon conditioning on \(y\).
 Thus the conditional spin law is the RFIM law \(\mu_a^{\xi,ty}\).

 \item \textbf{Conditional disorder law.}
 Completing the square shows that, given \(\sigma\), the disorder has
 the law of \(Y\) defined by
 \begin{equation}\label{eq:planted-observation}
  Y_x=g_x+t_x\sigma_x,\qquad x\in D_a,
 \end{equation}
 where the \(g_x\) are independent standard Gaussians, independent of
 \(\sigma\). Bowditch and Sun~\cite[(5.19) and Lemma~5.5]{BS}
 used the same Gaussian shift for fixed spins in their proof of
 quenched singularity.

 \item \textbf{Disorder marginal.}
 Integrating out the spins in the defining change of measure gives
 the disorder marginal \(\widehat Z_a^\xi(y)\mathbb P(dy)\).

\end{itemize}
In particular, we denote the \emph{planted disorder law}
by \(\widehat{\mathbb P}_a^\xi\). Thus
\[
 \widehat{\mathbb P}_a^\xi(dy)
 =\widehat Z_a^\xi(y)\,\mathbb P(dy).
\]
We write \(\mathbb E\) and \(\widehat{\mathbb E}_a^\xi\) for expectation
under \(\mathbb P\) and \(\widehat{\mathbb P}_a^\xi\), respectively.
Since the spin marginal under the planted law is the pure Ising
measure, for every spin observable~\(F\) we have
\begin{equation}\label{eq:spin-marginal}
 \widehat{\mathbb E}_a^\xi\bigl[\mu_a^{\xi,ty}(F)\bigr]
 =\mathbb E\bigl[\widehat Z_a^\xi(y)\,\mu_a^{\xi,ty}(F)\bigr]
 =\mu_a^\xi(F).
\end{equation}

Our main results concern plus boundary conditions. In this case, we
drop the superscript \(+\) from \(\mathbb Q_a^+\),
\(\widehat{\mathbb Q}_a^+\), \(\widehat Z_a^+\),
\(\widehat{\mathbb P}_a^+\), and \(\widehat{\mathbb E}_a^+\), and write
\(\mu_a^+=\mu_a^{+,0}\) and \(\mu_a^{ty}=\mu_a^{+,ty}\).

\subsection{Main results}
\label{subsec:main-results}

The planted law connects the pure Ising model and the RFIM.
Its two conditional laws and its spin marginal give three applications
to the study of planar Ising interfaces.
All three applications concern the critical inverse temperature
\(\beta_c\) of the square-lattice Ising model. We write \(\mu_a^h=\mu_a^{+,h}\).

For \(x\in D_a\), let \(C_a(x)\) be the square of side \(a\)
centred at \(x\). For a spin configuration \(\sigma\) on \(D_a\), set
\begin{equation}\label{eq:field}
 \Phi_a(\sigma)=a^{-1/8}\sum_{x\in D_a}\sigma_x\1_{C_a(x)}.
\end{equation}
We view \(\Phi_a(\sigma)\) as a distribution on \(D\) and write
\(\Gamma_a(\sigma)\) for the nested spin interfaces obtained from
\(\sigma\) by the leftmost rule. We omit the argument \(\sigma\) when the
configuration is clear from the context. For a sample \(\sigma_a^+\)
from \(\mu_a^+\), the pair \((\Phi_a(\sigma_a^+),\Gamma_a(\sigma_a^+))\)
has a joint scaling limit \((\Phi,\Gamma)\). The loop marginal
\(\Gamma\) has the nested \(\mathrm{CLE}_3\) law, as shown by Benoist
and Hongler~\cite{BH}.
On the triangular lattice, Cahen, Garban, and
Sep\'ulveda~\cite{CGS} proved the joint convergence and
showed that \(\Phi=F_D(\Gamma)\) for a Borel map \(F_D\).
They asked whether the field also determines the
loops~\cite[Open Problem~1]{CGS}.
Section~\ref{subsec:pure-inputs} recalls the argument and its
square-lattice adaptation.

To answer this question, we use the fact that under the planted law
the spins conditioned on the noisy observation follow the RFIM.
We draw two independent spin configurations given the same observation
and use disagreement estimates to compare their interfaces.

\begin{theorem}\label{thm:reconstruction}
For every bounded Jordan domain \(D\), there is a Borel map \(R_D\)
on the space of interior distributions such that, in the critical
joint scaling limit,
\begin{equation}\label{eq:reconstruction}
 \Gamma=R_D(\Phi)\qquad\text{almost surely}.
\end{equation}
Since \(\Phi=F_D(\Gamma)\) by~\cite{CGS}, we have \(\sigma(\Phi)=\sigma(\Gamma)\) after completion.
\end{theorem}

We now turn to interfaces in the RFIM. Huang, Papon and
Xia~\cite[Theorem~1.1]{HPX} established the scaling limit of a single
interface with Dobrushin boundary conditions. Under plus boundary
conditions and for \(t_x=a^{7/8}\), they proved joint tightness with
the disorder and quenched singularity of subsequential limits for the
outermost loops in a square~\cite[Theorem~1.2]{HPX} and for the nested
ensemble in smooth domains~\cite[Proposition~5.1]{HPX}.
Using the spin marginal under the planted law, we show that the same
map \(R_D\) reconstructs the RFIM interfaces. This identifies the joint
limit of the disorder, the magnetization field and the nested loops
along the full sequence.

Let \(\omega\) denote the Gaussian disorder. Its rescaling as a
distribution on \(D\) is
\begin{equation}\label{eq:disorder-field}
 W_a=a^{-1}\sum_{x\in D_a}\omega_x\1_{C_a(x)}.
\end{equation}
We work at the field strength
\begin{equation}\label{eq:rfim}
 t_x=a^{7/8}\lambda(x),
 \qquad \lambda\in C_b^1(D),\quad \inf_D\lambda>0.
\end{equation}
Given \(\omega\), let \(\sigma_a^\omega\) be a sample from
\(\mu_a^{t\omega}\). Let \(W\) be white noise on \(D\) with law
\(\gamma_D\). Given \(W\), sample \(\Phi_W\) from the quenched
magnetization law of Bowditch and Sun~\cite{BS}.

\Needspace{10\baselineskip}
\begin{theorem}\label{thm:rfim}
Suppose that \(D\) has piecewise \(C^1\) boundary and that the
lattice intersections \(D_a=D\cap a\Z^2\)
are simply connected. Then
\begin{equation}\label{eq:sample-limit}
 \bigl(W_a,\Phi_a(\sigma_a^\omega),\Gamma_a(\sigma_a^\omega)\bigr)
 \Longrightarrow
 \bigl(W,\Phi_W,R_D(\Phi_W)\bigr)
\end{equation}
in \(\cW_D\times\cH_D\times\cX_D\).
Here \(R_D\) is the same reconstruction map as in
Theorem~\ref{thm:reconstruction} and is fixed independently of \(W\).
Moreover, the conditional distribution of the field and loops on the
left given \(\omega\) converges in distribution to that of the field
and loops on the right given \(W\), jointly with the disorder.
This convergence is in \(\cW_D\times\mathcal P(\cH_D\times\cX_D)\).
The spaces are defined in Section~\ref{sec:spaces}.
\end{theorem}

Theorems~\ref{thm:reconstruction} and~\ref{thm:rfim}, together with
the results on the quenched magnetization law
in~\cite[Theorem~1.2]{BS},
give the following consequences for the RFIM loop ensembles.
For the nested loops, quenched singularity was proved for
subsequential limits in~\cite[Proposition~5.1]{HPX}.

To state them, write \(O_a(\sigma)=\Out(\Gamma_a(\sigma))\) and
\(O=\Out(\Gamma)\) for the outermost loops. Under the pure law,
\(O\) is non-nested \(\mathrm{CLE}_3\). The sampled field \(\Phi_W\)
gives the nested loop ensemble \(\Gamma_W=R_D(\Phi_W)\) and its
outermost layer \(O_W=\Out(\Gamma_W)\). We write \(\nu_W\) and
\(\nu_{W,\mathrm{out}}\) for their respective conditional laws given
\(W\), and \(\nu_{a,\mathrm{out}}^\omega\) for the conditional law of
\(O_a(\sigma_a^\omega)\) given \(\omega\).

\begin{corollary}\label{cor:rfim}
Under the hypotheses of Theorem~\ref{thm:rfim}, the following hold.
\begin{enumerate}
\item \emph{Reconstruction.}
For \(\gamma_D\)-almost every \(W\), the magnetization field and the
nested loops determine one another under the quenched law:
\[
 \Gamma_W=R_D(\Phi_W),\qquad \Phi_W=F_D(\Gamma_W)
 \quad\text{almost surely}.
\]

\item \emph{Quenched singularity.}
For \(\gamma_D\)-almost every \(W\), the nested loop law satisfies
\[
 \nu_W\perp\Law(\Gamma).
\]

\item \emph{Outermost loop convergence.}
The quenched law of the outermost loops converges jointly with the
disorder:
\[
 (W_a,\nu_{a,\mathrm{out}}^\omega)
 \Longrightarrow (W,\nu_{W,\mathrm{out}}).
\]

\item \emph{Annealed equivalence.}
The disorder-averaged laws satisfy
\begin{equation}\label{eq:annealed}
 \Law(\Phi_W,\Gamma_W)\sim\Law(\Phi,\Gamma),\qquad
 \Law(O_W)\sim\Law(O),
\end{equation}
where \(\sim\) denotes mutual absolute continuity.
\end{enumerate}
\end{corollary}

Our third application of planting concerns the outermost loops.
For a square and \(\lambda\equiv1\), quenched singularity of every
subsequential limit was proved in~\cite[Theorem~1.2]{HPX}. We give a new
proof using the conditional law of the disorder given the spins.

\begin{theorem}\label{thm:outermost-singularity}
In the setting of Theorem~\ref{thm:rfim}, let \((W,K)\) be any
subsequential limit of \((W_a,\nu_{a,\mathrm{out}}^\omega)\) in
\(\cW_D\times\mathcal P(\cX_D)\). Then
\(K\perp\Law(O)\) almost surely.
\end{theorem}

\Needspace{8\baselineskip}
\subsection{Related work}
\label{subsec:related-work}

The critical Ising magnetization field admits several geometric
representations. One expresses it as a sum of signed Fortuin--Kasteleyn
(FK) cluster area measures~\mbox{\cite{CCK,CGN,CN}}.
More recently, Alcalde L\'opez, Heeney and Lis~\cite{AHL} constructed
the magnetization field from two-valued sets of the Gaussian free
field (GFF) and independent random signs. Under plus boundary conditions,
Cahen, Garban and Sep\'ulveda~\cite{CGS} showed that the nested spin
interfaces alone determine the magnetization field.
Theorem~\ref{thm:reconstruction} proves the converse.

A closely related result holds for the two-dimensional GFF.
In the Miller--Sheffield coupling, the zero-boundary GFF and the
labelled nested \(\mathrm{CLE}_4\) determine one
another~\cite{ASW}. See also~\cite{Dub,SS} for the coupling of
the GFF with \(\mathrm{SLE}_4\). For the Ising model with plus
boundary conditions, no additional labels on the nested
\(\mathrm{CLE}_3\) are needed.

A similar question arises for loop-erased random walk. On the lattice,
a walk determines its loop erasure. Berestycki and Sauzedde~\cite{BeS}
recently proved that planar random walk and its loop erasure converge
jointly to a coupling of Brownian motion and \(\mathrm{SLE}_2\).
They asked whether the Brownian path determines the \(\mathrm{SLE}_2\)
curve in this coupling. See also Zhan~\cite{Zhan} for an earlier
construction of a loop erasure of planar Brownian motion.

Several recent works study the effect of near-critical perturbations
on Ising interfaces. For a deterministic magnetic field,
Papon~\cite{Papon} proved that the scaling limit of a single interface
is absolutely continuous with respect to \(\mathrm{SLE}_3\).
In the thermal direction, Garban and Kupiainen~\cite{GK} proved that
every subsequential scaling limit of the near-critical FK-Ising
configuration is singular with respect to its critical counterpart.
For a single spin interface in a square with Dobrushin boundary
conditions, Feng~\cite{Feng} proved that every subsequential scaling
limit in the same regime is mutually absolutely continuous with
respect to \(\mathrm{SLE}_3\).
For the RFIM, Bowditch and Sun~\cite[Theorem~1.2]{BS} proved quenched
singularity of the magnetization field. Huang, Papon and Xia~\cite{HPX}
showed that the limiting quenched law of a single interface is
absolutely continuous with respect to \(\mathrm{SLE}_3\), whereas
even the outermost spin loops exhibit quenched singularity.

\subsection{Proof overview}
\label{subsec:proof-overview}

We begin with Theorem~\ref{thm:reconstruction}. Fix two interior
points \(z,w\) and a nesting depth \(k\). Let \(F\) be the indicator
that a loop at depth \(k\) surrounds both points, and let \(F_a(\sigma)\)
be the corresponding lattice indicator. For points in a countable
dense set, these indicators identify which points lie in the same
loop interior at each depth. It therefore suffices to show that
\(\E[\Var(F\mid\Phi)]=0\).

A natural first step is to try to compute the continuum conditional
variance by passing to the limit in its lattice counterpart:
\[
 \E\bigl[\Var(F_a(\sigma)\mid\Phi_a(\sigma))\bigr]
 \overset{?}{\longrightarrow}
 \E\bigl[\Var(F\mid\Phi)\bigr].
\]
At every positive mesh, however, \(\Phi_a(\sigma)\) determines every
spin, so the left-hand side is identically zero. Taking its limit
therefore gives no further information about the continuum
conditional variance.
This is where the planted coupling comes in. We observe the spins
through the Gaussian field
\[
 Y_x=t_x\sigma_x+g_x,\qquad t_x=s a^{7/8}\chi(x),
\]
where the \(g_x\) are independent standard Gaussians, independent
of the spins. The cutoff \(\chi\) keeps the signal away from the
boundary, and \(s\) controls its strength. At fixed \(s,\chi\), the
rescaled observation converges to \(\mathcal Y=s\chi\Phi+G\), where
\(G\) is independent white noise.
The key step is to show that the expected conditional variance
of \(F_a\) given \(Y\) converges to that of \(F\) given \(\mathcal Y\).
Here \(\mathbb E\) averages over the pure limit and
the independent white noise \(G\).
Given \(\Phi\), the observation \(\mathcal Y\) and
the nesting answer \(F\) are independent. Hence
\[
 \E\bigl[\Var(F\mid\Phi)\bigr]
 \leq \E\bigl[\Var(F\mid\mathcal Y)\bigr]
 =\lim_{a\to0}\widehat{\mathbb E}_a
   \bigl[\Var_{\mu_a^{tY}}(F_a)\bigr].
\]
The equality follows from Lemma~\ref{lem:ising-risk},
proved in Section~\ref{subsec:conditional-variance}. On a fixed finite set of
orthonormal coordinates, adding Gaussian noise convolves the signal
law and its \(F_a\)-weighted counterpart with the heat kernel.
Using these densities, we first prove convergence of the expected
conditional variance of \(F_a\) given only these coordinates of the
observation. A bound on the overlap of two independent
signals controls the error from the discarded coordinates
uniformly as the mesh size \(a\) tends to zero.
Given \(Y\), the planted coupling gives the RFIM spin law
\(\mu_a^{tY}\). For two independent samples \(\sigma^1,\sigma^2\)
from this law,
\[
 2\Var_{\mu_a^{tY}}(F_a)
 =(\mu_a^{tY})^{\otimes 2}
   \bigl(F_a(\sigma^1)\ne F_a(\sigma^2)\bigr).
\]
This reduces the reconstruction problem for the pure Ising model
to the analysis of disagreements between two RFIM samples in the
same external field. Following Aizenman, Harel, and
Peled~\cite[Proposition~3.2]{AHP}, we compare the two samples by
swapping their disagreement components. By Corollary~\ref{cor:swap-marginals},
each intermediate spin configuration has law \(\mu_a^+\) after
averaging over \(Y\). We adapt the estimates of Ding, Huang, and
Xia~\cite{DHX} to
control the size of the disagreement components.

The disagreement set can have positive density even when its
components in the bulk are small. A local swap in the bulk can
change the macroscopic nesting answer only if it forces four
alternating arms from the region of the swap to a macroscopic scale.
Wu's four-arm exponent \(21/8>2\)~\cite[Theorem~1.2]{Wu}
makes the probability
of such a swap negligible after summing over all possible locations.

We next use the reconstruction theorem to identify the joint
quenched limit in Theorem~\ref{thm:rfim}. For a fixed disorder
realization \(y\), let \(J_a^y\) be the joint law of the magnetization
field and nested loops under \(\mu_a^{ty}\). By~\eqref{eq:spin-marginal},
\[
 \widehat{\mathbb E}_a[J_a^y]
 =\mathbb E[\widehat Z_a(y)J_a^y]
 =\Law_{\mu_a^+}(\Phi_a,\Gamma_a).
\]
To obtain tightness, we truncate the partition function as
in~\cite[Lemmas~4.1 and~5.2]{HPX}. Uniform integrability lets us
pass this equality to every subsequential limit. The pure
joint limit is supported on the graph of \(R_D\). Since the limiting
weight is strictly positive~\cite[Lemma~2.2]{BS},
every subsequential quenched limit is
almost surely supported on the same graph. Its field marginal is the
conditional law of \(\Phi_W\) given \(W\), which we denote by \(M_W\).
The graph and this marginal determine the joint law.

For Theorem~\ref{thm:outermost-singularity}, we ask what the outermost
loops reveal about the disorder under the planted law. Recall that
\(W=G+\lambda\Phi\). Given the outermost loops, the minus boundary
conditions in their interiors give \(W\) a negative conditional mean
there. This mean has infinite \(L^2\) norm over the loop interiors.
We use the loops to choose test functions \(f_n\) such that, given
the loops, the mean of \(W(f_n)\) tends to \(-\infty\) while its
variance stays bounded. If \(W\) is white noise independent of the
loops, then \(W(f_n)\) has conditional mean zero for every \(n\).
This gives an event of full measure under the planted law of
\((W,O)\) and zero measure under the product of white noise and
the pure outermost-loop law.

The limiting partition-function tilt is strictly positive, so the
same event has full measure under the limiting RFIM joint law.
Taking sections at fixed disorder gives quenched singularity of
the outermost-loop law.

\section*{Acknowledgements}

We are grateful to Yifan Gao and Gefei Cai for their generous
help at an early stage of this work and for sharing their valuable
insights with us.
F.~Huang is supported by the National Natural Science Foundation
of China (Grant Nos.~12231002, 12595284, 12595280), and by the
New Cornerstone Science Foundation through the New Cornerstone
Investigator Program and XPLORER PRIZE.

\section*{Statement on the use of AI}

The original proofs of Theorems~\ref{thm:rfim}
and~\ref{thm:outermost-singularity} grew out of extensive
discussions with AI in September 2026, and that of
Theorem~\ref{thm:reconstruction} emerged from further discussions
in October 2026.
We subsequently recognized that the two arguments share a
nontrivial mathematical structure.
Together with AI, we then reconstructed the proofs in their
entirety around this common structure.
We take full responsibility for the correctness of all the
proofs presented in this paper.
\section{Preliminaries}
\label{sec:preliminaries}

\subsection{Discretisation and continuum limits}
\label{sec:spaces}
\label{subsec:pure-inputs}
We use the regular square-lattice approximations \(D_a\)
from~\cite[Section~2.1]{BH} and the normalisations
in~\eqref{eq:field} and~\eqref{eq:disorder-field}.
Pairing \(\Phi_a\) with a smooth compactly supported test function
agrees asymptotically with the atomic normalisation
\(a^{15/8}\sum_x\sigma_x\delta_x\). The factor \(a^{-1}\) in \(W_a\)
gives unit white-noise covariance in the limit,
as in~\cite{BS}.

These normalisations explain the exponent in~\eqref{eq:rfim}. Under
the planted law, the shift of the rescaled disorder on \(C_a(x)\) is
\(a^{-1}t_x\sigma_x\). For \(t_x=a^{7/8}\lambda(x)\), this is
precisely \(\lambda(x)\) times the value of \(\Phi_a\) on \(C_a(x)\).

For the magnetization and disorder coordinates, respectively, fix
\begin{equation}\label{eq:spaces}
 \cH_D=\mathcal C_{\mathrm{loc},0}^{\alpha_\Phi}(D),
 \quad -1<\alpha_\Phi<-\tfrac18,\qquad
 \cW_D=\mathcal C_{\mathrm{loc},0}^{\alpha_W}(D),
 \quad \alpha_W<-1.
\end{equation}
These are separable little H\"older--Besov spaces, defined as the
closures of the smooth functions in the corresponding local
topologies. Tightness of the pure field follows
from~\cite[Theorem~1.2]{FM}. For the RFIM and the disorder we use
\cite[Theorem~1.1 and Section~4]{BS}. We use these results at slightly
stronger exponents and then apply the local compact
embeddings~\cite[Proposition~2.27]{FM}. Spaces of probability
measures carry the topology of weak convergence.

For the spin interfaces we use the local noncrossing leftmost rule
of~\cite[Section~2.5]{BH} and iterate the
outermost-loop construction inside each discovered loop%
~\cite[Section~6.2]{BH}. In the metric
of~\cite[Section 2.7]{BH}, matched loops are compared in the uniform
metric modulo reparametrisation, and an unmatched loop contributes
its diameter. We write \(\cX_D\) for the Polish completion%
~\cite[Lemma~5]{BH} and \(\Out\) for the map that
keeps the outermost loops, with a Borel extension to the completion.

Under the pure Ising law with plus boundary conditions at
\(\beta=\beta_c\), the field and the loops converge jointly:
\begin{equation}\label{eq:pure-limit}
 (\Phi_a,\Gamma_a)\Longrightarrow(\Phi,\Gamma),\qquad
 \Phi=F_D(\Gamma)\quad\text{almost surely},
\end{equation}
where \(F_D\) is Borel. The loop marginal is the nested
\(\mathrm{CLE}_3\) limit of~\cite[Theorem~6]{BH}. Its loops
are simple and disjoint, and only finitely many have diameter above
any fixed positive threshold%
~\cite[Lemmas~15 and~17 and Section~2.7]{BH}.

\begin{remark}
The joint convergence is stated for triangular
discretisations in~\cite[Theorem~1.1]{CGS}. The grid exploration is
illustrated for the square lattice in~\cite[Figure~3]{CGS}.
On the square lattice, the leftmost rule fixes the contour pairing
at four-valent dual vertices. The oriented explored contours, the grid and the plus
boundary then determine the revealed spins. The unexplored
components have the induced constant-sign boundary conditions and
the discrete Markov property used in~\cite[Proposition 3.1]{CGS}.
Applying~\cite[Theorem~6]{BH} and~\cite[Theorems~1.1--1.2]{CHI}
in this exploration gives~\eqref{eq:pure-limit}.
The same observation applies to the first-layer exploration
in~\cite[Section 6.2]{CGS}, which we use in the proof of
Lemma~\ref{lem:local-moments} to compute the conditional moments
of the disorder.
\end{remark}

Fix distinct \(z,w\in D\) and a nesting depth \(k\geq1\). For a
collection \(\gamma\) of disjoint simple loops with finitely many loops
above each positive diameter threshold, write
\begin{equation}\label{eq:nesting-count}
 N_{z,w}(\gamma)=\#\{\ell\in\gamma:z,w\in\Int\ell\},
 \qquad F(\gamma)=\1_{\{N_{z,w}(\gamma)\geq k\}}.
\end{equation}
It tests whether \(z\) and \(w\) lie inside the same loop of depth
\(k\). The observable we seek to recover from the magnetization field
is \(F(\Gamma)\) for the limiting ensemble \(\Gamma\).

On the lattice, choose nearest sites \(z_a,w_a\in D_a\) to \(z,w\),
with ties broken deterministically. The contours \(\Gamma_a(\sigma)\)
are read directly from the spins using the leftmost rule. Set
\begin{equation}\label{eq:lattice-nesting-count}
 F_a(\sigma)
 =\1_{\{\#\{\ell\in\Gamma_a(\sigma):z_a,w_a\in\Int\ell\}\geq k\}}.
\end{equation}
Here and in~\eqref{eq:nesting-count}, \(\Int\ell\) is the set of
points off \(\ell\) about which its winding number is nonzero.

\subsection{The disagreement Ising model}
\label{subsec:ising-disagreements}

We study spin disagreements using the extended Ising representation
introduced in~\cite[Section~2]{AHP} and developed for the
critical RFIM in~\cite[Sections~2.3--2.7]{DHX}. The extended graph is obtained by
subdividing each original edge \(\{x,y\}\) at its midpoint \(m_{xy}\).
Original vertices carry spins in \(\{-1,1\}\), edge midpoints carry
spins in \(\{-1,0,1\}\), and adjacent extended spins differ by at
most one.
Write \(\bar\mu_a^{\xi,h}\) for the extended Ising measure with
boundary condition \(\xi\) and external field \(h\), and abbreviate
\(\bar\mu_a^{+,h}\) to \(\bar\mu_a^h\). If
\(\bar\sigma\sim\bar\mu_a^{\xi,h}\), then
\(\bar\sigma|_{D_a}\sim\mu_a^{\xi,h}\).

For a pair of extended configurations
\((\bar\sigma^1,\bar\sigma^2)\), let \(\cD\) be the subgraph of
the extended graph induced by the vertices
\[
 \{u:\bar\sigma_u^1\ne\bar\sigma_u^2\}.
\]
A half-edge belongs to \(\cD\) exactly when its endpoints both disagree.
Connectivity in \(\cD\) is defined by paths of these half-edges.
In particular, a path in \(\cD\) can traverse the original edge
\(\{x,y\}\) precisely when \(x,m_{xy},y\) all disagree. We call the
connected components of \(\cD\) the disagreement components.

We use the following form of~\cite[Proposition~3.2]{AHP},
which allows us to select components by their vertex sets.

\begin{lemma}\label{lem:exchange}
Let \(\bar\mu\) be an extended Ising law with fixed boundary spins.
For a pair of extended configurations \((\bar\sigma^1,\bar\sigma^2)\),
let \(\mathcal C\) be the collection of disagreement components.
Select components using only their vertex sets, and let
\(S=S(\mathcal C)\) be the union of the selected vertex sets. Define
\(T(\bar\sigma^1,\bar\sigma^2)=(\bar\tau^1,\bar\tau^2)\) by
\[
 (\bar\tau_u^1,\bar\tau_u^2)=
 \begin{cases}
  (\bar\sigma_u^2,\bar\sigma_u^1), & u\in S,\\
  (\bar\sigma_u^1,\bar\sigma_u^2), & u\notin S.
 \end{cases}
\]
Then \(T\) preserves \(\cD\) and
\[
 T_*(\bar\mu\otimes\bar\mu)=\bar\mu\otimes\bar\mu.
\]
\end{lemma}

\begin{proof}
The swap preserves the unordered pair at each vertex, hence it
preserves \(\cD\) and \(S\). Thus \(T^2=\id\).
On an edge leaving \(S\), the two replicas agree at the exterior
endpoint. Swapping the interior endpoint therefore interchanges
the two edge weights, as on edges entirely inside \(S\).
The product of the two field weights is preserved at every vertex.
The product law is thus invariant under \(T\).
\end{proof}

\begin{corollary}\label{cor:swap-marginals}
Let \(Y\sim\widehat{\mathbb P}_a^\xi\). Given \(Y\), draw two
independent configurations from \(\bar\mu_a^{\xi,tY}\). After any
fixed number of swaps as in Lemma~\ref{lem:exchange}, the conditional
law of the pair given \(Y\) is still
\(\bar\mu_a^{\xi,tY}\otimes\bar\mu_a^{\xi,tY}\).
If \(\tau\) is the restriction of either configuration to the
original vertices, then
\[
 \Law(\tau\mid Y)=\mu_a^{\xi,tY},
 \qquad
 \Law(\tau)=\mu_a^\xi.
\]
\end{corollary}
\begin{proof}
For fixed \(Y\), apply Lemma~\ref{lem:exchange} at each step
with \(\bar\mu=\bar\mu_a^{\xi,tY}\). Restriction to the original
vertices gives the first identity. Averaging over \(Y\) and
applying~\eqref{eq:spin-marginal} gives the second.
\end{proof}

For the crossing estimates, let \(\cD^{+}\) be the subgraph induced
by the vertices \(u\) at which \(\bar\sigma_u^1>\bar\sigma_u^2\).
The sign of \(\bar\sigma_u^1-\bar\sigma_u^2\) is constant on each
disagreement component. Indeed, each half-edge in \(\cD\) joins an
original vertex \(u\) to a midpoint \(v\). If
\(\bar\sigma_u^1=+1\) and \(\bar\sigma_u^2=-1\), then
\(\bar\sigma_v^1\geq0\geq\bar\sigma_v^2\), and the ordering at \(v\)
is strict because \(v\in\cD\). Interchanging the replicas gives the
reverse ordering. Thus \(\cD^{+}\) is a union of components of
\(\cD\).
For two independent extended configurations in the same external field
\(h\), let
\(\mu_{U,h}^{+/-}\) be the product law with plus boundary conditions in
the first configuration and minus boundary conditions in the second.
Write \(\cD_\partial\) for the vertices in the components of
\(\cD^{+}\) meeting the boundary. By~\cite[Proposition~3.1(2)]{AHP}
and~\cite[Proposition~2.5(1)]{DHX}, for every original vertex \(x\),
\begin{equation}\label{eq:disagreement-identity}
 \mu_{U,h}^{+/-}(x\in\cD_\partial)
 =\tfrac12\bigl(\langle\sigma_x\rangle_{U,h}^+
                -\langle\sigma_x\rangle_{U,h}^-\bigr).
\end{equation}
The product order raises the first configuration and lowers the
second. By~\cite[Definition~2.8 and Lemmas~2.9--2.10]{DHX}, the
product law satisfies FKG in this order. For any pair of boundary
conditions, the probability of an increasing event is at most its
probability under \(\mu_{U,h}^{+/-}\). This applies in particular
to crossings in \(\cD^+\).

When counting sites in \(\cD_\partial\), we include only
original vertices. On \(\Z^2\), write \(\Lambda_r(z)=(z+[-r,r]^2)\cap\Z^2\) and
\(\Lambda_r=\Lambda_r(0)\).

\section{Critical reconstruction}
\label{sec:reconstruction}

Throughout the rest of the paper, we fix \(\beta=\beta_c\).

Fix a countable dense set \(\mathcal Q\subset D\). At each depth
\(k\), the indicators in~\eqref{eq:nesting-count} tell us which pairs
of points in \(\mathcal Q\) lie inside the same loop. This determines
each loop \(\ell\) at that depth, since
\(\ell=\partial\overline{\mathcal Q\cap\Int\ell}\).
Thus, to prove
Theorem~\ref{thm:reconstruction}, it suffices to show that
\[
  \E\bigl[\Var(F(\Gamma)\mid\Phi)\bigr]=0
\]
for every pair of distinct points \(z,w\in\mathcal Q\) and every
\(k\geq1\).

Conditioning instead on \(s\chi\Phi+G\), with \(G\) independent
white noise, can only increase the expected conditional variance.
For fixed \(s,\chi\), we show in Section~\ref{subsec:conditional-variance}
that this upper bound is the limit of its lattice counterpart.
On the lattice it equals half the probability that two samples drawn
independently given the same observation disagree on \(F_a\)
(Section~\ref{subsec:reconstruction-proof}).

To bound this probability, we turn one sample into the other by
swapping disagreement components (Section~\ref{subsec:disagreement-swaps}).
A swap near \(\partial D\cup\{z,w\}\) can change \(F_a\) only if a
macroscopic loop comes close to this set. By Proposition~\ref{prop:mixing},
long components in the bulk are unlikely when \(s\) is large. A local swap can change \(F_a\) only
if four interface strands cross an annulus. Since the four-arm
exponent exceeds two, the resulting bound tends to zero even after
we sum over all the boxes.

\Needspace{6\baselineskip}
\subsection{Proof of Theorem~\ref{thm:reconstruction}}
\label{subsec:reconstruction-proof}

Fix distinct \(z,w\in D\) and a nesting depth \(k\geq1\).
We use the indicators \(F(\Gamma)\) and \(F_a(\sigma)\) defined
in~\eqref{eq:nesting-count} and~\eqref{eq:lattice-nesting-count}.
Our goal is to determine \(F(\Gamma)\) from \(\Phi\), that is, to
tell whether a loop at depth \(k\) surrounds both points.

Write \(d=|z-w|\). A loop surrounding two points contains both
in its convex hull, so its diameter is at least their distance.
Since \(|z_a-w_a|\to d\), for all sufficiently small \(a\) we need
only consider loops of diameter at least \(d/2\) in either count.

To check continuity, suppose that \(\Gamma_a\to\Gamma\) in
\(\cX_D\) and choose matchings as in Section~\ref{sec:spaces} with
errors tending to zero. Every loop
of diameter at least \(d/2\) in either ensemble is then matched for
small \(a\). The diameters of two matched loops differ by at most
twice the matching error, so it suffices to follow the finitely many
loops of \(\Gamma\) of diameter at least \(d/4\). Almost surely none
of these loops passes through \(z\) or \(w\), by the nesting
construction of \(\mathrm{CLE}_3\)~\cite[Section~1]{SSW}.

For each such loop \(\ell\), parametrise its partner \(\ell_a\)
so that \(\ell_a\to\ell\) uniformly. For \(u=z,w\) and all sufficiently
small \(a\),
\[
  \|(\ell_a-u_a)-(\ell-u)\|_\infty < \dist(u,\ell).
\]
The straight-line homotopy from \(\ell_a-u_a\) to \(\ell-u\) therefore
avoids the origin, so the two winding numbers agree. Hence the two
counts agree for all sufficiently small \(a\). Including the marked
points in~\eqref{eq:pure-limit} and applying the continuous mapping
theorem gives
\[
  (\Phi_a,\Gamma_a,F_a)\Longrightarrow(\Phi,\Gamma,F(\Gamma)).
\]

At discrete mesh, \(\Phi_a\) determines every spin, so
\(\Var(F_a\mid\Phi_a)=0\) at every mesh size. To compare observations
across scales, it is natural to smooth the spin signal first. In
finite dimensions, adding independent Gaussian noise convolves the
signal law with a heat kernel. The planted coupling gives a way to
do this while keeping the conditional spin law tractable. Given the
noisy observation, the spins follow an RFIM.

For \(\rho>0\) small relative to \(|z-w|\) and the distances of
\(z,w\) from \(\partial D\), set
\begin{equation}\label{eq:reconstruction-bulk}
 K_\rho=\{x\in D:\dist(x,\partial D\cup\{z,w\})\geq\rho\}.
\end{equation}
For each such \(\rho\), fix a cutoff \(\chi_\rho\in C_c^\infty(D)\)
with \(0\leq\chi_\rho\leq1\) and \(\chi_\rho=1\) on the
\(\rho/4\)-neighbourhood of \(K_\rho\).
Write \(\chi=\chi_\rho\) and take \(s>0\).

With \(t_x=sa^{7/8}\chi(x)\), the planted observation
in~\eqref{eq:planted-observation} becomes
\begin{equation}\label{eq:local-observation}
 Y_x=sa^{7/8}\chi(x)\sigma_x+g_x.
\end{equation}
Here \(\sigma\sim\mu_a^+\), and the \(g_x\) are independent standard
Gaussians, independent of \(\sigma\). The signal has full
strength on \(K_\rho\) and vanishes near the boundary. Given \(Y\),
the spin law is \(\mu_a^{tY}\).
Here \(\widehat{\mathbb E}_a\) denotes expectation over
the planted observation \(Y\) for the current choice of \(a,s,\chi\).

The continuum observation is \(\mathcal Y=s\chi\Phi+G\), where \(G\)
is white noise independent of \((\Phi,\Gamma)\).
We also use \(\mathbb E\) for expectation under
\(\gamma_D\), the white-noise limit of the rescaled lattice Gaussian
disorder. For functions of \(G,\Phi,\Gamma\), it denotes expectation
under their independent coupling \(\gamma_D\otimes\Law(\Phi,\Gamma)\).
Let
\(\widehat{\mathbb Q}_{s,\chi}\) denote the joint law of
\((\mathcal Y,\Phi,\Gamma)\).
For a spin observable \(U_a\), its conditional variance given
the full observation \(Y\) is \(\Var_{\mu_a^{tY}}(U_a)\).
The following lemma allows us to pass to the limit after averaging
this variance over \(Y\).

\Needspace{10\baselineskip}
\begin{lemma}\label{lem:ising-risk}
Fix \(s,\chi\) as above and let \(U_a\) be uniformly bounded spin
observables. Suppose that for every finite family of smooth test
functions \(\psi_1,\ldots,\psi_m\) on \(D\),
\[
 (U_a,s\Phi_a(\chi\psi_1),\ldots,s\Phi_a(\chi\psi_m))
 \Longrightarrow (U,s\Phi(\chi\psi_1),\ldots,s\Phi(\chi\psi_m)).
\]
We extend \(\widehat{\mathbb Q}_{s,\chi}\) to include \(U\), taking
\(G\) independent of \((U,\Phi,\Gamma)\). Then
\begin{equation}\label{eq:ising-risk}
 \lim_{a\to0}\widehat{\mathbb E}_a\Var_{\mu_a^{tY}}(U_a)
 =
 \mathbb E_{\widehat{\mathbb Q}_{s,\chi}}
 \Var_{\widehat{\mathbb Q}_{s,\chi}}(U\mid\mathcal Y).
\end{equation}
In particular, this applies to \(U_a=f(\Gamma_a)\) and
\(U=f(\Gamma)\) when \(f\) is bounded and almost surely continuous
at \(\Gamma\).
\end{lemma}

We prove Lemma~\ref{lem:ising-risk} in
Section~\ref{subsec:conditional-variance}.
We now bound the left-hand side of~\eqref{eq:ising-risk} for
\(U_a=F_a\) by comparing two spin configurations.
Given \(Y\), let \(\sigma^1,\sigma^2\) be independent samples from
\(\mu_a^{tY}\). Since \(F_a\) is an indicator,
\begin{equation}\label{eq:conditional-replicas}
 \widehat{\mathbb E}_a\Var_{\mu_a^{tY}}(F_a)
 =
 \frac12\widehat{\mathbb E}_a
 \Big[(\mu_a^{tY})^{\otimes2}
 \bigl(F_a(\sigma^1)\ne F_a(\sigma^2)\bigr)\Big].
\end{equation}
The geometric argument that follows estimates the probability that
these two samples give different nesting answers.

\begin{proposition}\label{prop:zero-risk}
Fix a nesting indicator in~\eqref{eq:nesting-count} and a target
\(\alpha>0\). For all sufficiently small \(\rho>0\), use the
cutoff \(\chi_\rho\) fixed above. There exists \(s_0<\infty\)
such that, for every fixed \(s\geq s_0\),
\[
 \limsup_{a\to0}
 \widehat{\mathbb E}_a\Big[(\mu_a^{tY})^{\otimes2}
 \bigl(F_a(\sigma^1)\ne F_a(\sigma^2)\bigr)\Big]
 <\alpha.
\]
\end{proposition}

We will prove Proposition~\ref{prop:zero-risk} in
Section~\ref{subsec:disagreement-swaps}. Together with
Lemma~\ref{lem:ising-risk}, it gives the reconstruction from \(\Phi\).

\begin{proof}[Proof of Theorem~\ref{thm:reconstruction}]
Fix \(z,w,k\) as above. Given \(\alpha>0\), take
\(\rho\) sufficiently small and then fix \(s\geq s_0\) as in
Proposition~\ref{prop:zero-risk}. By the joint convergence of
\((F_a,\Phi_a)\) proved above, Lemma~\ref{lem:ising-risk}
applies with \(U_a=F_a\). Since
\(\mathcal Y=s\chi\Phi+G\) is obtained from \(\Phi\) by adding
independent noise to \(s\chi\Phi\), the conditional variance
decomposition and~\eqref{eq:conditional-replicas} give
\begin{equation}\label{eq:total-risk}
 \E\Var(F(\Gamma)\mid\Phi)
 \leq \mathbb E_{\widehat{\mathbb Q}_{s,\chi}}\Var_{\widehat{\mathbb Q}_{s,\chi}}(F(\Gamma)\mid s\chi\Phi+G)
 =\lim_{a\to0}\widehat{\mathbb E}_a\Var_{\mu_a^{tY}}(F_a)
 <\alpha/2.
\end{equation}
Letting \(\alpha\downarrow0\) shows that
\(F(\Gamma)\) is measurable with respect to the completion of
\(\sigma(\Phi)\).

Fix a countable dense set \(\mathcal Q\subset D\). This
measurability holds simultaneously for all the indicators in
\eqref{eq:nesting-count} with distinct \(z,w\in\mathcal Q\) and
\(k\geq1\).

A loop has depth \(k\) if it is surrounded by
exactly \(k-1\) other loops. For distinct \(z,w\in\mathcal Q\), the
condition \(N_{z,w}\geq k\) means that \(z\) and \(w\) lie inside
the same loop of depth \(k\). Declare \(z\) and \(w\) equivalent
at depth \(k\) if \(z=w\) or \(N_{z,w}\geq k\). The classes with
at least two points are precisely the sets \(\mathcal Q\cap\Int\ell\)
for loops \(\ell\) of depth \(k\). Each such set is dense in
\(\Int\ell\), so the boundary of its closure is \(\ell\).
The depth and the positive exterior sign fix its orientation.

On the full-measure Borel class of collections
of disjoint simple loops, the winding-number tests in
\eqref{eq:nesting-count} give a Borel injection into a countable
product of copies of \(\{0,1\}\). By the Lusin--Souslin theorem
\cite[Corollary~15.2]{Kechris}, its image is Borel and the inverse
on that image is Borel. Each indicator has a Borel version as a
function of \(\Phi\) by the Doob--Dynkin lemma
\cite[Lemma~1.13]{Kallenberg}.
Applying the inverse to this countable vector and extending by a
fixed loop ensemble when it falls outside the image gives a Borel
map \(R_D\) with \(\Gamma=R_D(\Phi)\) almost surely. The converse
reconstruction in~\eqref{eq:pure-limit} gives equality of the
completed sigma-fields.
\end{proof}

\subsection{Disagreement swaps}
\label{subsec:disagreement-swaps}

Given \(Y\), we take two independent samples from \(\mu_a^{tY}\).
We turn the first into the second by swapping disagreement components
in groups.
Corollary~\ref{cor:swap-marginals} allows us to use pure Ising
estimates to bound the probability that a swap changes the nesting
indicator.

We use the extended Ising representation
from Section~\ref{subsec:ising-disagreements}. Given \(Y\), draw
\[
 (\bar\sigma^1,\bar\sigma^2)
 \sim \bar\mu_a^{tY}\otimes\bar\mu_a^{tY},
 \qquad
 \sigma^j=\bar\sigma^j|_{D_a},\quad j=1,2.
\]
Let \(\cD\) be the disagreement graph of the two extended samples.
Write
\[
 \cD=\bigsqcup_{j=1}^m\mathcal C_j,
 \qquad
 \mathscr C=\{\mathcal C_1,\ldots,\mathcal C_m\}
\]
for its decomposition into connected components and the collection
of those components. We group the components into swaps according
to their location and diameter.

Let \(\mathscr C_\rho\) be the components meeting the bulk set
\(K_\rho\) defined in~\eqref{eq:reconstruction-bulk}.
\[
 \mathscr C_\rho
 =\{\mathcal C\in\mathscr C:
       V(\mathcal C)\cap K_\rho\ne\varnothing\}.
\]
Here \(V(\mathcal C)\) is the extended vertex set of \(\mathcal C\).

Even when every component meeting \(K_\rho\) is small, swapping
them all at once could change spins throughout the bulk. To localize
the changes, fix \(0<\delta\ll\rho\) and a grid of squares of side \(\delta\). Enumerate the boxes meeting \(K_\rho\)
as \(\mathsf B_1,\ldots,\mathsf B_n\). Then
\[
 K_\rho=\bigsqcup_{i=1}^n(K_\rho\cap\mathsf B_i),
 \qquad n\leq 4\mathrm{diam}(D)^2\delta^{-2}.
\]
We examine the boxes in the order \(\mathsf B_1,\ldots,\mathsf B_n\).
At \(\mathsf B_i\), we give the label \(i\) to every unlabelled
component in \(\mathscr C_\rho\) that has an extended vertex in
\(\mathsf B_i\). Thus a component meeting several boxes receives
only the label of the first box it meets. Let \(\mathscr C_i\)
consist of the components labelled \(i\) whose diameter is less
than \(\delta\).
Every component in \(\mathscr C_i\) is contained in the
\(\delta\)-neighbourhood of \(\mathsf B_i\).

We group the remaining components into two more swaps. The first
takes all large components meeting \(K_\rho\), and the second
takes all components avoiding it. Set
\[
 \mathscr C_{n+1}
 =\{\mathcal C\in\mathscr C_\rho:\diam(\mathcal C)\geq\delta\},
 \qquad
 \mathscr C_{n+2}=\mathscr C\setminus\mathscr C_\rho,
 \qquad
 \mathcal G^c=\{\mathscr C_{n+1}\ne\varnothing\}.
\]

At step \(i\), we swap all components in \(\mathscr C_i\).
For the given pair, write \(\mathsf{Swap}_i(\sigma^1)\) for
the original-site configuration of the first replica after the
first \(i\) steps. Explicitly, let
\[
 S_i=D_a\cap\bigcup_{k=1}^i\ \bigcup_{\mathcal C\in\mathscr C_k}
 V(\mathcal C),
 \qquad
 \bigl(\mathsf{Swap}_i(\sigma^1)\bigr)_x
 =
 \begin{cases}
  \sigma_x^2,&x\in S_i,\\
  \sigma_x^1,&x\in D_a\setminus S_i.
 \end{cases}
\]
Since the family \(\mathscr C_1,\ldots,\mathscr C_{n+2}\),
with empty sets omitted, forms a partition of
\(\mathscr C\), we swap each disagreement component exactly once.
The two configurations agree off \(\cD\), so
\[
 \mathsf{Swap}_0(\sigma^1)=\sigma^1,
 \qquad
 \mathsf{Swap}_{n+2}(\sigma^1)=\sigma^2.
\]
Write \((\bar\sigma^{1,i},\bar\sigma^{2,i})\) for the pair of
extended configurations after \(i\) steps.
The choice of components at each step depends only on their vertex
sets, which the swaps preserve.
Thus Corollary~\ref{cor:swap-marginals} with \(\xi=+\) gives,
for \(0\leq i\leq n+2\),
\[
 \Law\bigl((\bar\sigma^{1,i},\bar\sigma^{2,i})\mid Y\bigr)
 =\bar\mu_a^{tY}\otimes\bar\mu_a^{tY},
 \qquad
 \Law\bigl(\mathsf{Swap}_i(\sigma^1)\bigr)=\mu_a^+.
\]

A swap of large bulk components can change macroscopic connections.
We show that the event \(\mathcal G^c\) of having such a component
has small probability when \(s\) is large. We apply Proposition~\ref{prop:mixing}
below after rescaling the lattice to mesh one.

Let \(\Lambda\) be a finite lattice domain and let \(\sigma\) have a
pure critical Ising law on \(\Lambda\) with boundary condition \(\xi\).
For a standard Gaussian field \(g\) on \(\Lambda\), independent of
\(\sigma\), and a strength \(\theta>0\), set
\begin{equation}\label{eq:planted-field}
 Y_x=\theta\sigma_x+g_x,\qquad
 h_x=\theta Y_x=\theta g_x+\theta^2\sigma_x.
\end{equation}
Write \(\widehat{\mathbb P}_{\Lambda,\theta}^{\xi}\) for the marginal law
of \(Y\) and \(\widehat{\mathbb E}_{\Lambda,\theta}^{\xi}\) for
expectation under this law. In the estimate below, we first compute
the crossing probability at the field \(h=\theta Y\) and then
average over the observation. The scale \(M\) is chosen so that
\(\theta M^{7/8}\) has a fixed small size. We then bound crossings
on the larger scale \(N\) in terms of the ratio \(N/M\).

\begin{proposition}\label{prop:mixing}
There are constants \(t_0>0\), \(K_0\geq1\), \(C<\infty\), and
\(\zeta>0\) with the following property. For a given \(\theta\), use an integer box scale \(M\) on which
the effective strength \(\theta M^{7/8}\) is of order \(t_0\).
More precisely, suppose
\[
 t_0/2\leq\theta M^{7/8}\leq t_0.
\]
If \(\Lambda_{6N}\subset\Lambda\) and \(K=N/M\geq K_0\), then
\begin{equation}\label{eq:mixing}
 \widehat{\mathbb E}_{\Lambda,\theta}^{\xi}
 \mu_{\Lambda_{6N},h}^{+/-}(\cD_\partial\cap\Lambda_N\ne\varnothing)
 \leq CK^{-\zeta}.
\end{equation}
The constants are uniform in the domain \(\Lambda\) and boundary
condition \(\xi\) of the pure Ising model used to generate \(Y\).
\end{proposition}
We prove Proposition~\ref{prop:mixing} in
Section~\ref{sec:mixing-proof}.

\begin{proof}[Proof of Proposition~\ref{prop:zero-risk}]

Let \(\mathrm{Piv}_i\) be the event that the \(i\)th swap changes
the nesting answer,
\[
 \mathrm{Piv}_i
 =\bigl\{F_a\bigl(\mathsf{Swap}_{i-1}(\sigma^1)\bigr)
     \ne F_a\bigl(\mathsf{Swap}_i(\sigma^1)\bigr)\bigr\},
 \qquad 1\leq i\leq n+2.
\]
The sequence of swaps starts at \(\sigma^1\) and ends at
\(\sigma^2\). If \(F_a(\sigma^1)\ne F_a(\sigma^2)\), at least one
swap must therefore change \(F_a\). The converse need not hold,
since a later swap may restore the initial value. Moreover, the
swap at step \(n+1\) is empty on \(\mathcal G\), so
\(\mathrm{Piv}_{n+1}\subseteq\mathcal G^c\). Thus
\[
 \{F_a(\sigma^1)\ne F_a(\sigma^2)\}
 \subseteq \bigcup_{i=1}^{n+2}\mathrm{Piv}_i
 \subseteq \mathcal G^c
       \cup\bigcup_{i=1}^n\mathrm{Piv}_i
       \cup\mathrm{Piv}_{n+2}.
\]
We bound the three terms on the right separately.

\Needspace{10\baselineskip}

Let \(\mathsf N_\rho\) be the \(2\rho\)-neighbourhood of
\(\partial D\cup\{z,w\}\). Let \(q(\rho)\) be the limit superior
as \(a\to0\) of the probability under \(\mu_a^+\) that a loop of
diameter at least \(\lvert z-w\rvert/2\) visits \(\mathsf N_\rho\).
For fixed \(0<\delta\ll\rho\) and \(0<\eta<5/8\), and for all
sufficiently large \(s\), we claim the following three estimates,
where proofs are postponed.
\begin{align}
 \limsup_{a\to0}
 \widehat{\mathbb E}_a
       (\bar\mu_a^{tY})^{\otimes2}(\mathrm{Piv}_{n+2})
 &\leq 2q(\rho),\label{eq:boundary-cost}\\
 \limsup_{a\to0}\sum_{i=1}^n\widehat{\mathbb E}_a
       (\bar\mu_a^{tY})^{\otimes2}(\mathrm{Piv}_i)
 &\leq C_{\rho,\eta}\delta^{5/8-\eta},\label{eq:exchange-cost}\\
 \limsup_{a\to0}\widehat{\mathbb E}_a
       (\bar\mu_a^{tY})^{\otimes2}(\mathcal G^c)
 &\leq C\delta^{-2}(\delta s^{8/7})^{-\zeta}.\label{eq:bad-components}
\end{align}
By the union bound, it suffices to make the three right-hand
sides sum to less than \(\alpha\).
Almost surely only finitely many loops of \(\Gamma\) have diameter
at least \(\lvert z-w\rvert/4\), and all stay at positive distance
from \(\partial D\cup\{z,w\}\)~\cite[Lemma~15 and proof of Theorem~6]{BH},
\cite[Section~1]{SSW}. By~\eqref{eq:pure-limit} and the loop matching
in Section~\ref{subsec:reconstruction-proof}, \(q(\rho)\to0\) as
\(\rho\downarrow0\).

We first take \(\rho\) small enough that \(2q(\rho)<\alpha/3\),
then \(\delta\) small enough that \(C_{\rho,\eta}\delta^{5/8-\eta}<\alpha/3\).
Then the right-hand side of~\eqref{eq:bad-components} is less
than \(\alpha/3\) for all sufficiently large \(s\).
\end{proof}

\begin{proof}[Proof of~\eqref{eq:boundary-cost}]
The last swap changes only spins outside \(K_\rho\).
For small \(a\), all the contours outside \(\mathsf N_\rho\),
including their local pairings, agree before and after the swap.
If the nesting answer changes, a loop surrounding both marked
sites must visit \(\mathsf N_\rho\) in one of the two
configurations. Such a loop has diameter at least
\(\lvert z-w\rvert/2\) for small \(a\). Applying
Corollary~\ref{cor:swap-marginals} at steps \(n+1\) and \(n+2\)
and taking a union bound gives \(2q(\rho)\) in the limit superior.
\end{proof}

For the box swaps, we use the following local estimate. Write
\(Q_r(x)\) for the square of \(\ell^\infty\)-radius \(r\) centred at
\(x\). A configuration \(\sigma\) belongs to
\(\mathsf{Piv}_a(Q_r(x))\) if there is a configuration \(\tau\)
whose spins agree with those of \(\sigma\) outside \(Q_r(x)\)
and for which \(F_a(\sigma)\ne F_a(\tau)\).

The following claim shows that a pivotal modification forces
a four-arm event and thus results in a power law decay in the
radius ratio \(r/R\).

\begin{claim}\label{clm:local-pivotal}
Suppose \(0<4r<R\), \(Q_{2R}(x)\Subset D\), and \(Q_R(x)\)
contains neither \(z\) nor \(w\). Then for every \(\eta>0\),
\begin{equation}\label{eq:local-pivotal}
 \limsup_{a\to0}\mu_a^+\bigl(\mathsf{Piv}_a(Q_r(x))\bigr)
 \leq C_\eta(r/R)^{21/8-\eta}.
\end{equation}
\end{claim}

\begin{figure}[!htb]
\centering
\begin{tikzpicture}[x=4.05mm,y=4.05mm,line join=round,line cap=round]
  \foreach \offset/\gap/\sample/\answer in {0/0/\sigma/1,19/0.5/\tau/0}{
    \begin{scope}[shift={(\offset,0)}]
      \foreach \side in {-1,1}{
        \begin{scope}[xscale=\side]
          \draw[fill=black!10,line width=.9pt]
            (\gap,-.5) -- (2.5,-.5) -- (2.5,-1.5) -- (3.5,-1.5)
            -- (3.5,-2.5) -- (6.5,-2.5) -- (6.5,-1.5) -- (7.5,-1.5)
            -- (7.5,1.5) -- (6.5,1.5) -- (6.5,2.5) -- (3.5,2.5)
            -- (3.5,1.5) -- (2.5,1.5) -- (2.5,.5) -- (\gap,.5)
            \ifnum\answer=0 -- cycle\fi;
        \end{scope}
      }
      \foreach \i in {-8,...,8}{
        \foreach \j in {-3,...,3}{
          \pgfmathtruncatemacro{\site}{
            (abs(\i)==5 && \j==0) ? 2 :
            ((\j==0 && abs(\i)>=\gap && abs(\i)<=7) ||
             (abs(\j)==1 && abs(abs(\i)-5)<=2) ||
             (abs(\j)==2 && abs(abs(\i)-5)<=1)) }
          \ifcase\site
            \draw[line width=.48pt]
              (\i-.19,\j) -- (\i+.19,\j) (\i,\j-.19) -- (\i,\j+.19);
          \or
            \draw[line width=.8pt] (\i-.21,\j) -- (\i+.21,\j);
          \fi
        }
      }
      \node at (-5,0) {\small \(z_a\)};
      \node at (5,0) {\small \(w_a\)};
      \draw[dash pattern=on 2.3pt off 1.6pt,line width=.8pt]
        (-1.5,-1.5) rectangle (1.5,1.5);
      \node at (0,-4.25) {\small \(F_a(\sample)=\answer\)};
    \end{scope}
  }
\end{tikzpicture}
\par\small
\caption{The two configurations differ only at the centre of the
dashed square \(Q_r(x)\). Both marked sites have spin \(-1\).
In \(\sigma\) a single contour surrounds \(z_a\) and \(w_a\).
Changing the central spin to \(+1\) splits this contour into two,
each surrounding just one marked site in \(\tau\).}
\label{fig:local-pivotal}
\end{figure}
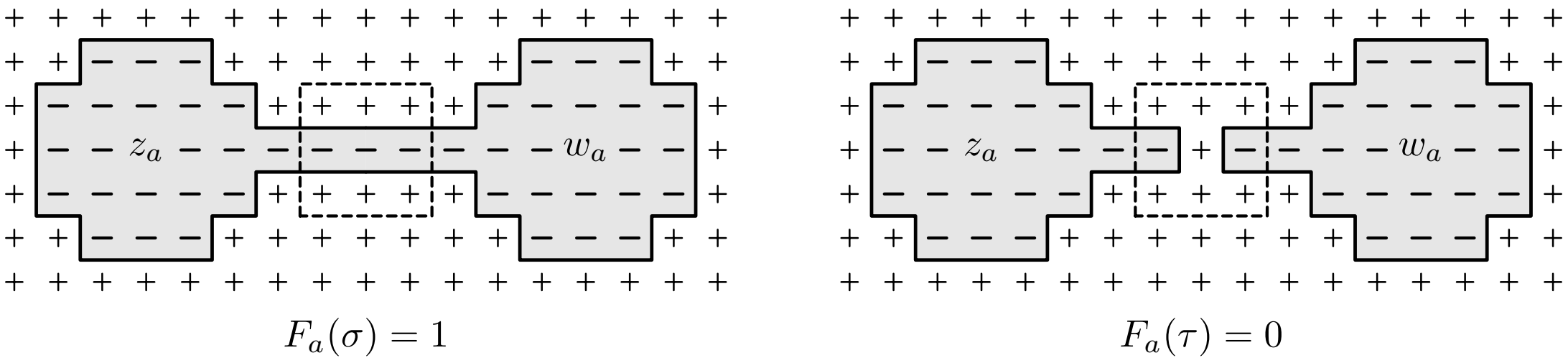

\begin{proof}[Proof of~\eqref{eq:exchange-cost}]
Let \(x_i\) be the centre of \(\mathsf B_i\). The spins changed
at step \(i\) are exactly those in \(S_i\setminus S_{i-1}\).
Since the components in \(\mathscr C_i\) stay within distance
\(\delta\) of \(\mathsf B_i\), we have
\[
 S_i\setminus S_{i-1}\subseteq Q_{2\delta}(x_i),
 \qquad 1\leq i\leq n.
\]

The spins therefore agree outside \(Q_{2\delta}(x_i)\) before
and after the swap. Using the configuration after step \(i\)
as the witness in the definition of local pivotality gives
\[
 \mathrm{Piv}_i
 \subseteq
 \bigl\{\mathsf{Swap}_{i-1}(\sigma^1)
        \in\mathsf{Piv}_a(Q_{2\delta}(x_i))\bigr\}.
\]
See Figure~\ref{fig:local-pivotal} for an illustration of
local pivotality when \(k=1\).
By Corollary~\ref{cor:swap-marginals} at step \(i-1\),
\[
 \widehat{\mathbb E}_a\bigl[
      (\bar\mu_a^{tY})^{\otimes2}(\mathrm{Piv}_i)\bigr]
 \leq \mu_a^+\bigl(\mathsf{Piv}_a(Q_{2\delta}(x_i))\bigr).
\]
Each box \(\mathsf B_i\) meets \(K_\rho\), so its centre
\(x_i\) lies within distance \(\delta\) of \(K_\rho\).
Choosing \(\delta\) much smaller than \(\rho\), we have
\(8\delta<\rho/8\) and \(Q_{\rho/4}(x_i)\Subset D\setminus\{z,w\}\).
Applying Claim~\ref{clm:local-pivotal} with \(r=2\delta\) and
\(R=\rho/8\) gives, for each \(1\leq i\leq n\),
\[
 \limsup_{a\to0}\widehat{\mathbb E}_a
   \bigl[(\bar\mu_a^{tY})^{\otimes2}(\mathrm{Piv}_i)\bigr]
 \leq \limsup_{a\to0}\mu_a^+
   \bigl(\mathsf{Piv}_a(Q_{2\delta}(x_i))\bigr)
 \leq C_\eta\left(\frac{16\delta}{\rho}\right)^{21/8-\eta}.
\]
For fixed \(\rho\) and \(\delta\), the number of boxes is independent
of \(a\). Summing this bound over \(i=1,\ldots,n\) and using
\(n\leq 4\diam(D)^2\delta^{-2}\), we obtain
\[
 \begin{aligned}
 \limsup_{a\to0}\sum_{i=1}^n\widehat{\mathbb E}_a
   \bigl[(\bar\mu_a^{tY})^{\otimes2}(\mathrm{Piv}_i)\bigr]
 &\leq \sum_{i=1}^n\limsup_{a\to0}\widehat{\mathbb E}_a
   \bigl[(\bar\mu_a^{tY})^{\otimes2}(\mathrm{Piv}_i)\bigr]\\
 &\leq n C_\eta\left(\frac{16\delta}{\rho}\right)^{21/8-\eta}
 \leq C_{\rho,\eta}\delta^{5/8-\eta}.
 \end{aligned}
\]
This proves~\eqref{eq:exchange-cost}.
\end{proof}

\begin{proof}[Proof of~\eqref{eq:bad-components}]
To apply Proposition~\ref{prop:mixing}, subdivide each
\(\mathsf B_i\) into \(32^2\) squares of side \(b=\delta/32\).
Let \(\mathcal B_b\) consist of those meeting \(K_\rho\), so
\(|\mathcal B_b|\leq32^2n\). For each \(Q\in\mathcal B_b\), choose
\(x_Q\in a\Z^2\) nearest the centre of \(Q\) and set
\[
 N=\lceil b/a\rceil,\qquad U_Q=x_Q+a\Lambda_N,\qquad
 V_Q=x_Q+a\Lambda_{6N}.
\]
For \(a\leq b/8\), the square \(Q_{7b}(x_Q)\) contains
\(Q\cup V_Q\cup\partial V_Q\) and has diameter
\(14\sqrt2\,b<\delta<\rho/4\), so \(\chi=1\) there.
Any disagreement component of diameter at least \(\delta\)
meeting \(Q\) must leave this square. It meets \(U_Q\) even if
it touches \(Q\) only at a midpoint, since an adjacent vertex
in the component lies within \(\ell^\infty\)-distance
\(b/2+a\leq aN\) of \(x_Q\).

Thus \(\mathcal G^c\) forces a disagreement path from some
\(U_Q\) to \(\partial V_Q\). By Section~\ref{subsec:ising-disagreements},
either \(\bar\sigma^1>\bar\sigma^2\) or \(\bar\sigma^1<\bar\sigma^2\)
along the entire path. For fixed \(Y\), the two crossing events
are equally likely by symmetry of the samples. Hence, writing
\(A_Q^+=\{U_Q\overset{\cD^+}{\longleftrightarrow}\partial V_Q\}\),
\[
 (\bar\mu_a^{tY})^{\otimes2}(\mathcal G^c)
 \leq 2\sum_{Q\in\mathcal B_b}(\bar\mu_a^{tY})^{\otimes2}(A_Q^+).
\]
Set \(\theta=sa^{7/8}\). Conditioning on both samples' boundary
spins and applying~\cite[Lemma~2.10]{DHX} as in
Section~\ref{subsec:ising-disagreements} gives
\[
 (\bar\mu_a^{tY})^{\otimes2}
 \bigl(A_Q^+\mid\sigma^1|_{\partial V_Q},\sigma^2|_{\partial V_Q}\bigr)
 \leq\mu_{V_Q,\theta Y}^{+/-}(\cD_\partial\cap U_Q\ne\varnothing).
\]

Since \(\chi=1\) on \(V_Q\), the observations
in~\eqref{eq:local-observation} and~\eqref{eq:planted-field} agree
there. Thus for \(\Lambda=(D_a-x_Q)/a\), the law of
\((Y_{x_Q+au})_{u\in\Lambda_{6N}}\) is the restriction of
\(\widehat{\mathbb P}_{\Lambda,\theta}^+\) to \(\Lambda_{6N}\).
For fixed sufficiently large \(s\) and small \(a\),
\(M=\lfloor(t_0/\theta)^{8/7}\rfloor\) satisfies
\[
 t_0/2\leq\theta M^{7/8}\leq t_0,\qquad
 K=N/M\geq\frac{\delta s^{8/7}}{32t_0^{8/7}}\geq K_0.
\]
Averaging and applying Proposition~\ref{prop:mixing} yields
\[
 \widehat{\mathbb E}_a\bigl[(\bar\mu_a^{tY})^{\otimes2}(A_Q^+)\bigr]
 \leq\widehat{\mathbb E}_{\Lambda,\theta}^{+}\bigl[
 \mu_{\Lambda_{6N},\theta Y}^{+/-}(\cD_\partial\cap\Lambda_N\ne\varnothing)
 \bigr]\leq CK^{-\zeta}.
\]
Summing over \(Q\) and using \(n\leq4\diam(D)^2\delta^{-2}\) gives
\[
 \limsup_{a\to0}\widehat{\mathbb E}_a
 \bigl[(\bar\mu_a^{tY})^{\otimes2}(\mathcal G^c)\bigr]
 \leq 2\cdot32^2 n\,C'(\delta s^{8/7})^{-\zeta}
 \leq C\delta^{-2}(\delta s^{8/7})^{-\zeta}.\qedhere
\]
\end{proof}

\begin{proof}[Proof of Claim~\ref{clm:local-pivotal}]
Write \(Q_R=Q_R(x)\) and suppose that \(\sigma\) and \(\tau\)
agree outside \(Q_r(x)\). The four spins at the corners of a face
determine the contour edges at its dual vertex and their pairing.
Thus any affected dual vertex lies within \(\ell^\infty\)-distance
\(a/2\) of a changed spin. Since each incident edge has length
\(a\), taking \(r_a=r+2a\) places all affected edges and pairings
strictly inside \(Q_{r_a}(x)\).
Cut the contours at \(\partial Q_R\), using a microscopic
perturbation of the square boundaries for transversality. Let
\(S\) be the cut points whose inward strands reach \(\partial Q_{r_a}(x)\)
before returning to \(\partial Q_R\).
See Figure~\ref{fig:cut-points}, where the filled points form \(S\).
The strands from \(S\) to
\(\partial Q_{r_a}(x)\) are common to both configurations. Each cut point
outside \(S\) is paired to another such point by the same strand
inside \(Q_R\). In either configuration the remaining points in
\(S\) are paired among themselves, so \(|S|\) is even.

\begin{figure}[!htb]
\centering
\begin{tikzpicture}[x=18mm,y=18mm,line cap=round,
  strand/.style={line width=1pt},
  pairing/.style={line width=1.6pt},
  cut/.style={circle,fill=black,inner sep=1.65pt},
  other/.style={circle,draw,fill=white,
    line width=.8pt,inner sep=1.55pt}]
  \foreach \offset/\panel in {0/1,2.85/2,5.7/3}{
    \begin{scope}[shift={(\offset,0)}]
      \draw[line width=.55pt] (-1,-1) rectangle (1,1);
      \draw[fill=black!6,dash pattern=on 2pt off 1.4pt,
        line width=.65pt] (-.24,-.24) rectangle (.24,.24);
      \draw[strand] (-.42,1) .. controls (-.35,.57) and (.23,.49) .. (.42,1);
      \node[other] at (-.42,1) {};
      \node[other] at (.42,1) {};
      \foreach \side in {-1,1}{
        \begin{scope}[xscale=\side]
          \draw[strand] (1,.46) .. controls (.69,.46) and (.60,.12) .. (.24,.12);
          \node[cut] at (1,.46) {};
          \ifnum\panel>1
            \draw[strand] (1,-.46) .. controls (.62,-.46) and (.59,-.12) .. (.24,-.12);
            \node[cut] at (1,-.46) {};
          \fi
        \end{scope}
      }
      \node[left] at (-1,.46) {\small \(1\)};
      \node[right] at (1,.46) {\small \(2\)};
      \ifnum\panel>1
        \node[right] at (1,-.46) {\small \(3\)};
        \node[left] at (-1,-.46) {\small \(4\)};
      \fi
      \ifnum\panel<3
        \draw[pairing] (-.24,.12) .. controls (-.09,.12) and (.09,.07) .. (.24,.12);
      \fi
      \ifcase\panel\or
        \node at (0,-1.27) {\small \( (1,2) \)};
      \or
        \draw[pairing] (-.24,-.12) .. controls (-.09,-.12) and (.09,-.07) .. (.24,-.12);
        \node at (0,-1.27) {\small \( (1,2),\ (3,4) \)};
      \or
        \foreach \side in {-1,1}{
          \draw[pairing,xscale=\side] (.24,.12) .. controls (.05,.12) and (.05,-.12) .. (.24,-.12);
        }
        \node at (0,-1.27) {\small \( (1,4),\ (2,3) \)};
      \fi
    \end{scope}
  }
\end{tikzpicture}
\par\small
\caption{Cut points on \(\partial Q_R\). The strand joining the two
open circles returns to \(\partial Q_R\) before reaching the dashed
square \(Q_{r_a}(x)\). The filled points form \(S\). With two such
points the pairing is forced (left). With four, the same strands
in the annulus admit two different noncrossing pairings inside the
dashed square (middle and right).}
\label{fig:cut-points}
\end{figure}
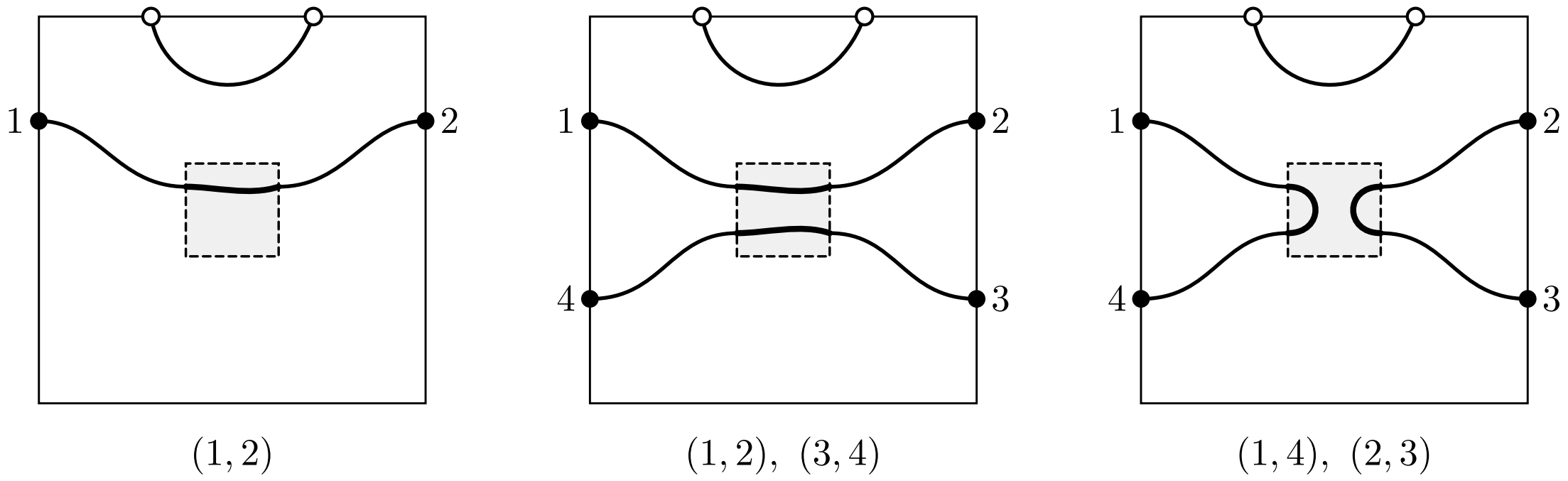

\Needspace{8\baselineskip}
If \(|S|\leq2\), the pairing is unique, so the same exterior arcs
form each loop. For small \(a\), both marked sites lie outside \(Q_R\).
Changing the joining arcs inside \(Q_R\) preserves the winding about
each site, and loops inside \(Q_R\) surround neither site.
Thus a change in \(F_a\) requires \(|S|\geq4\).
Writing
\(\mathcal A_4^{\mathrm{cont}}(Q_{r_a}(x),Q_R)\) for four disjoint
contour strands crossing this annulus, we have
\[
 \mathsf{Piv}_a(Q_r(x))
 \subseteq\mathcal A_4^{\mathrm{cont}}(Q_{r_a}(x),Q_R).
\]
Related annular arguments for pivotal clusters appear in~\cite{DHX,HPX}.

A contour arm is a strand of a dual interface. The event
in~\cite[Theorem~1.2]{Wu} requires four disjoint
nearest-neighbour spin paths on the primal lattice, with alternating
signs in cyclic order.
To pass from contour arms to spin arms, we use the smaller annulus
with inner radius \(2r\) and outer radius \(R/2\). The extra space
at both ends allows for small changes in the contours and their
adjacent spin paths when passing to the scaling limit.

By~\cite[Theorem~6 and Remark~7]{BH}, we can match the
leftmost and rightmost contours in the same configuration and
follow the four crossing strands on the smaller annulus in
disjoint neighbourhoods of their limiting arcs. When several strands come
from the same loop, trimming their ends separates the corresponding
compact parameter intervals of the simple limiting loop.

Choose four consecutive crossing strands in cyclic order.
Between two consecutive strands, any other interface piece is a closed loop or returns to the same boundary of the
annulus. Such pieces do not separate the two spanning strands,
so the signs on their facing sides agree. The spin signs on
the same circumferential side of the four strands therefore alternate.
On the plus side we follow the leftmost contour, and on the minus
side we use the matching rightmost contour, whose respective
adjacent spin paths are nearest-neighbour paths~\cite[Section~2.5]{BH}.
K\"ohler-Schindler and Lehmkuehler~\cite[Section~6, proof of
Theorem~1.1]{KSL} use a similar comparison of two discrete
approximations of the same limiting interface.

It follows that, at fixed \(r,R\), the probability of four contour
arms without four alternating spin arms on the smaller annulus
tends to zero. By~\cite[Theorem~1.2, Corollary~5.4 and (5.4)]{Wu},
we obtain the bound \(C_\eta(r/R)^{21/8-\eta}\), since shrinking the annulus
changes the ratio of its radii by only a constant factor.
\end{proof}

\subsubsection{Planted crossing estimate}\label{sec:mixing-proof}

We follow the strategy used in the proof of~\cite[Proposition~3.15]{DHX},
adapting it to the planted field defined in~\eqref{eq:planted-field}.
For \(M\) as in Proposition~\ref{prop:mixing}, cover
\(\Lambda_{2N}\setminus\Lambda_N\) by boxes \(Q_i=\Lambda_M(z_i)\)
with bounded overlap.

Let \(\mathtt{Around}_i\) be the event that a circuit in
\(\cD^+\) surrounds \(Q_i\) in \(\Lambda_{2M}(z_i)\setminus Q_i\).

\begin{definition}\label{def:good-box}
Following~\cite[Definition~3.16]{DHX}, we call \(Q_i\)
\emph{good} for the field \(h\) if and only if both conditions below
hold.
\begin{enumerate}[label=(\roman*)]
\item For every pair of boundary conditions
\(\xi^1,\xi^2\) on \(\partial\Lambda_{5M}(z_i)\),
\[
 \bar\mu_{\Lambda_{5M}(z_i),h}^{\xi^1}
 \otimes\bar\mu_{\Lambda_{5M}(z_i),h}^{\xi^2}
 (\mathtt{Around}_i)\geq c_{22}^4,
\]
where \(c_{22}\) is the constant in~\cite[Theorem~3.11]{DHX}
with \(\iota=4\).
\item There is a set \(J_i\subseteq Q_i\) with
\(|J_i|\geq 2M^2\) such that for every \(x\in J_i\),
\[
 \mu_{\Lambda_{4M}(x),h}^{+/-}(x\in\cD_\partial)
 \geq \tfrac12\mu_{\Lambda_{4M}(x),0}^{+/-}(x\in\cD_\partial).
\]
\end{enumerate}
Otherwise \(Q_i\) is \emph{bad}.
\end{definition}

Whether \(Q_i\) is good depends only on the field in
\(\Lambda_{5M}(z_i)\). Lemma~\ref{lem:uniform-volume} gives an
a priori upper bound of \(CN/\theta\) on the expected number of
sites in \(\cD_\partial\cap\Lambda_{3N}\). For fixed \(h\),~\eqref{eq:box-volume}
shows that a good box \(Q_i\) contains at least \(cM^{15/8}\) sites
of \(\cD_\partial\) in expectation, conditional on \(\cD_\partial\)
reaching \(Q_i\). Summing over good boxes and averaging over the
planted field, we find that the expected number of good boxes
reached by \(\cD_\partial\) is at most
\[
 C\frac{N/\theta}{M^{15/8}}
 =\frac{CK}{\theta M^{7/8}}\leq C'K,\qquad K=N/M.
\]

Lemma~\ref{lem:tortuosity} quantifies the tortuosity of
crossings, which we expect to have dimension greater than one. With probability at least \(1-CK^{-\zeta}\), every crossing
of the annulus by \(\cD_\partial\) visits at least \(cK^{1+\zeta}\)
distinct \(M\)-boxes. These boxes form a connected set, so
Lemma~\ref{lem:bad-animals} ensures that at least half are good
except on an event of exponentially small probability. Since
\(\cD_\partial\) must cross the annulus to reach \(\Lambda_N\),
Markov's inequality bounds the crossing probability by
\(CK/K^{1+\zeta}=CK^{-\zeta}\) up to these errors, giving~\eqref{eq:mixing}.

Fix \(h\) and a good box \(Q_i\). Let
\(A_i=\{\cD_\partial\cap Q_i\ne\varnothing\}\).
By FKG and~\cite[(5.10)--(5.11)]{DHX},
\begin{equation}\label{eq:box-volume}
 \mu_{\Lambda_{6N},h}^{+/-}\bigl[|\cD_\partial\cap Q_i|\bigr]
 \geq cM^{15/8}\mu_{\Lambda_{6N},h}^{+/-}(A_i).
\end{equation}
To see this, let \(E_i\) be the event that a circuit in
\(\cD_\partial\) surrounds \(Q_i\) in \(\Lambda_{2M}(z_i)\setminus Q_i\).
On \(A_i\cap\mathtt{Around}_i\), the path from the boundary to
\(Q_i\) meets the circuit, so \(E_i\) occurs. By FKG,
\[
 \mu_{\Lambda_{6N},h}^{+/-}(E_i)
 \geq \mu_{\Lambda_{6N},h}^{+/-}(A_i)
        \,\mu_{\Lambda_{6N},h}^{+/-}(\mathtt{Around}_i)
 \geq c_{22}^4\,\mu_{\Lambda_{6N},h}^{+/-}(A_i),
\]
where the second step uses (i) conditional on the boundary spins
of \(\Lambda_{5M}(z_i)\). By~\cite[Corollary~2.12 and Lemma~2.13]{DHX},
for every \(x\in J_i\),
\[
 \mu_{\Lambda_{6N},h}^{+/-}(x\in\cD_\partial\mid E_i)
 \geq\mu_{\Lambda_{4M}(x),h}^{+/-}(x\in\cD_\partial)
 \geq\tfrac12\mu_{\Lambda_{4M}(x),0}^{+/-}(x\in\cD_\partial)
 \geq cM^{-1/8},
\]
where the last two inequalities follow from (ii) and~\cite[(2.3)]{DHX}.
Summing over \(x\in J_i\) and using \(|J_i|\geq2M^2\) proves~\eqref{eq:box-volume}.

To sum~\eqref{eq:box-volume} along a crossing, we need to
control the probability that a box is bad under the planted law.
We do this by bounding the second moment of the density of the
planted observation on \(\Lambda_{5M}(z_i)\) relative to standard
Gaussian disorder.
This second moment involves squares of spin correlations
under the pure Ising law \(\mu_{R,0}^{\xi}\) on a rectangle \(R\).
We need a bound uniform in the boundary condition \(\xi\).

Fix a rectangle \(R\) whose sides are comparable to \(M\). For a
finite set \(I\subset R\), write \(\sigma_I=\prod_{x\in I}\sigma_x\)
and set
\[
 F_R(I)=\prod_{x\in I}
 \bigl(1\vee\dist(x,\partial R\cup(I\setminus\{x\}))\bigr)^{-1/8}.
\]

\begin{lemma}\label{lem:correlations}
For every boundary condition $\xi$,
\begin{equation}\label{eq:correlations}
 |\mu_{R,0}^{\xi}(\sigma_I)|\leq C^{|I|}F_R(I),\qquad
 \sum_{|I|=k}F_R(I)^2\leq\frac{C^kM^{7k/4}}{(k!)^{3/4}}.
\end{equation}
\end{lemma}

\begin{proof}
Take disjoint squares around the marked sites, each with radius one
quarter of the distance to the nearest other marked site or the
boundary. Given the exterior of these squares, the spins at their
centres are independent. By FKG and spin flip, the absolute
conditional mean at each centre is bounded by the plus-boundary
one-point function. The first inequality follows from~\cite[(2.3)]{DHX},
using \(|\sigma_x|=1\) for sites at bounded separation.
The second inequality follows from~\cite[Lemma~3.1, (3.5)]{DHX}.
For the corresponding integral estimate, see~\cite[Lemma~8.3, (8.16)]{CSZ}.
\end{proof}

\begin{lemma}\label{lem:local-planted-comparison}
Let \(R\) be a rectangle with side lengths comparable to \(M\geq1\).
Write \(\gamma_R\) for product standard Gaussian measure on \(\R^R\)
and \(L_R=d\widehat{\mathbb P}_{R,\theta}^{\xi}/d\gamma_R\) for the
density of \(Y_R\) when the spins in \(R\) have law \(\mu_{R,0}^\xi\).
If \(\theta M^{7/8}\leq Ct_0\), then
\[
 \E_g L_R(g)^2\leq C^2,\qquad
 \widehat{\mathbb P}_{R,\theta}^{\xi}(A)\leq C\sqrt{\gamma_R(A)}
\]
for every Borel set \(A\subseteq\R^R\), uniformly in the boundary
condition \(\xi\).

Now let \(R\subseteq\Lambda\) and generate \(Y\) on \(\Lambda\)
by~\eqref{eq:planted-field} with boundary condition \(\xi\).
Let \(\xi_R\) equal \(\sigma\) on \(\partial R\cap\Lambda\) and
\(\xi\) on \(\partial R\setminus\Lambda\). Then, almost surely,
\[
 \mu_{\Lambda,0}^{\xi}\otimes\gamma_\Lambda
 \bigl(Y_R\in A\mid(\sigma_x,Y_x)_{x\in\Lambda\setminus R}\bigr)
 =\widehat{\mathbb P}_{R,\theta}^{\xi_R}(A)
 \leq C\sqrt{\gamma_R(A)}.
\]
\end{lemma}

\begin{proof}
Let \(\sigma,\tau\) be independent samples from
\(\mu_{R,0}^{\xi}\). We first integrate the product of the two Gaussian
likelihoods over \(g\), then expand the resulting exponential over
subsets of \(R\). Applying Lemma~\ref{lem:correlations} gives
\begin{align}\label{eq:local-likelihood}
 \E_g L_R(g)^2
 &=\E_{\sigma,\tau}\exp\left\{\theta^2\sum_{x\in R}\sigma_x\tau_x\right\}\notag\\
 &=\cosh(\theta^2)^{|R|}
 \sum_{I\subset R}\tanh(\theta^2)^{|I|}\mu_{R,0}^{\xi}(\sigma_I)^2\notag\\
 &\leq \exp\{C\theta^4M^2\}
 \sum_{k\geq0}\frac{(C\theta^2M^{7/4})^k}{(k!)^{3/4}}.
\end{align}
The right-hand side is bounded when \(\theta M^{7/8}\leq Ct_0\).
By Cauchy--Schwarz,
\[
 \widehat{\mathbb P}_{R,\theta}^{\xi}(A)
 =\int_A L_R\,d\gamma_R
 \leq \bigl(\E_g L_R(g)^2\bigr)^{1/2}\sqrt{\gamma_R(A)}.
\]
By the spatial Markov property and independence of the noise,
given \((\sigma_x,Y_x)_{x\in\Lambda\setminus R}\) the pairs
\((\sigma_x,g_x)_{x\in R}\) have law
\(\mu_{R,0}^{\xi_R}\otimes\gamma_R\).
Applying the preceding bound with boundary condition \(\xi_R\)
proves the conditional inequality.
\end{proof}

By~\cite[(5.17)]{DHX}, for \(\theta M^{7/8}\leq t_0\)
with \(t_0\) sufficiently small, the probability that \(Q_i\)
is bad for \(h=\theta g\) is at most \(C\exp\{-ct_0^{-1/2}\}\).
Taking \(R=\Lambda_{5M}(z_i)\) in Lemma~\ref{lem:local-planted-comparison}
gives, uniformly in the boundary condition \(\xi\),
\[
 \mu_{\Lambda,0}^{\xi}\otimes\gamma_\Lambda
 \bigl(Q_i\text{ is bad for }\theta Y\mid
       (\sigma_x,Y_x)_{x\in\Lambda\setminus R}\bigr)
 \leq C\exp\{-ct_0^{-1/2}\}=:p.
\]
If the \(k\) enlarged boxes \(\Lambda_{5M}(z_i)\) are disjoint,
successive conditioning gives a probability at most \(p^k\)
that all \(k\) boxes \(Q_i\) are bad. We sum over connected
sets as in~\cite[proof of Lemma~3.36]{DHX}.

\begin{lemma}\label{lem:bad-animals}
In a region of side \(O(N)\), where \(N=KM\), consider boxes whose
enlarged supports lie in \(\Lambda\). The probability of
finding a connected set of at least \(L\) boxes with at least half
of them bad satisfies
\begin{equation}\label{eq:bad-animals}
 \widehat{\mathbb P}_{\Lambda,\theta}^{\xi}\left(\begin{array}{c}
 \text{some connected set of at least }L\text{ boxes}\\[-2pt]
 \text{has at least half its boxes bad}
 \end{array}\right)\leq CK^2\exp\{-cL\}.
\end{equation}
\end{lemma}

\begin{proof}
In a given connected set of \(j\) boxes with at least half bad, there
are at least \(cj\) bad boxes with disjoint enlarged supports.
For any fixed choice of these boxes, the conditional bound
above gives probability at most \(p^{cj}\) that all are bad. There
are at most \(2^j\) choices of subcollection and \(C^j\) connected
sets containing a given box. Summing over sizes and locations
gives~\eqref{eq:bad-animals}.
\end{proof}

To use the upper bound \(CK\) on the expected number of good
boxes reached, we show that, with high probability, every disagreement
crossing visits at least \(cK^{1+\zeta}\) boxes. We derive this
version of~\cite[Theorem~3.32]{DHX} for a fixed external field \(h\)
from~\cite[Lemma~5.1]{DHX} and~\cite{AB}. For related bounds on
the length of disagreement paths, see~\cite[Proposition~3.1]{DX}
and~\cite[Theorem~5.5]{AHP}.

\begin{lemma}\label{lem:tortuosity}
There exist \(c,\zeta>0\) and \(C<\infty\) such that, for every
fixed field \(h\),
\[
 \mu_{\Lambda_{6N},h}^{+/-}\left(\begin{array}{c}
 \text{some path in }\cD_\partial
       \text{ crosses }\Lambda_{2N}\setminus\Lambda_N\\
 \text{visiting fewer than }cK^{1+\zeta}\text{ distinct boxes }Q_i
 \end{array}\right)\leq CK^{-\zeta}.
\]
\end{lemma}

\begin{proof}
Every such path lies in \(\cD^+\). Conditional on the
configurations outside the annulus, the probability of any increasing
event in \(\cD^+\) is at most its probability under plus/minus
boundary conditions on both boundaries by~\cite[Corollary~2.12]{DHX}.
By~\cite[Lemma~5.1]{DHX}, the probability of simultaneous crossings
of \(k\) well-separated rectangles is at most \((1-c)^k\).

After rescaling the annulus by \(N\), this verifies hypothesis
H2 of~\cite{AB} for paths in \(\cD^+\) with a cutoff of order \(1/N\),
as in~\cite[(5.3)]{DHX}. By~\cite[(6.4) and (6.8)]{AB},
there are constants
\(u>1\), \(\gamma>1\), and \(q\in(0,1)\) with
the following property. Outside an event of probability at most
\(Cq^j\), every crossing has \(u\)-capacity at the microscopic cutoff
at least \(c\gamma^{-uj}\), since its rescaled diameter is bounded
below by a positive constant. The visited \(M\)-boxes give a cover at
a scale \(\ell\asymp 1/K\), which we take above the microscopic cutoff.
By~\cite[(1.21)]{AB}, their number is at least \(cK^u\gamma^{-uj}\).
With \(j=\lfloor b\log K\rfloor\) and
\(b>0\) small enough that \(u-bu\log\gamma>1\), we can fix
\[
 0<\zeta<\min\{u-bu\log\gamma-1,\ b\log(1/q)\}.
\]
With this choice, \(cK^u\gamma^{-uj}\geq cK^{1+\zeta}\)
and \(Cq^j\leq C'K^{-\zeta}\), uniformly in the external field \(h\)
and the boundary conditions on the annulus.
\end{proof}

It remains to bound the expected number of sites in
\(\Lambda_{3N}\) connected to \(\partial\Lambda_{6N}\) by paths
in \(\cD^+\). Given the planted spins, \(h=\theta^2\sigma+\theta g\),
so we need a bound uniform in the deterministic field \(v=\theta^2\sigma\).

\begin{lemma}\label{lem:uniform-volume}
For every integer \(r\geq1\) and every deterministic field \(v\)
on \(\Lambda_{2r}\),
\begin{equation}\label{eq:integrated-volume}
 \int_{\R}\mu_{\Lambda_{2r},v+s\1_{\Lambda_r}}^{+/-}
 \bigl[|\cD_\partial\cap\Lambda_r|\bigr]\,ds\leq C.
\end{equation}
Consequently, for \(\theta>0\) and independent standard Gaussians
\(g=(g_x)_{x\in\Lambda_{2r}}\),
\begin{equation}\label{eq:gaussian-volume}
 \E_g\Bigl[\mu_{\Lambda_{2r},v+\theta g}^{+/-}
 \bigl[|\cD_\partial\cap\Lambda_r|\bigr]\Bigr]\leq \frac{Cr}{\theta}.
\end{equation}
\end{lemma}

\begin{proof}
Differentiating the log partition functions and
using~\eqref{eq:disagreement-identity} gives
\[
 \frac12\frac{d}{ds}\log
 \frac{Z_{\Lambda_{2r},v+s\1_{\Lambda_r}}^{+}}
      {Z_{\Lambda_{2r},v+s\1_{\Lambda_r}}^{-}}
 =\mu_{\Lambda_{2r},v+s\1_{\Lambda_r}}^{+/-}
  \bigl[|\cD_\partial\cap\Lambda_r|\bigr].
\]
As \(s\to\pm\infty\), the spins in \(\Lambda_r\) are pinned to
\(\pm1\). Thus the integral in~\eqref{eq:integrated-volume} equals
\[
 \frac12\log
 \frac{Z_{\Lambda_{2r}\setminus\Lambda_r,v}^{++}
       Z_{\Lambda_{2r}\setminus\Lambda_r,v}^{--}}
      {Z_{\Lambda_{2r}\setminus\Lambda_r,v}^{+-}
       Z_{\Lambda_{2r}\setminus\Lambda_r,v}^{-+}}
 \leq C
\]
by~\cite[Lemma~5.3]{DHX}. The two signs specify the outer and inner
boundary conditions, respectively. See also~\cite{AP} for the
integration in \(s\).

We now separate the average of \(g\) on \(\Lambda_r\) from its fluctuations. Set
\[
 G=\frac{1}{\sqrt{|\Lambda_r|}}\sum_{x\in\Lambda_r}g_x,\qquad
 g=g^\perp+\frac{G}{\sqrt{|\Lambda_r|}}\,\1_{\Lambda_r}.
\]
Then \(G\) is standard normal and independent of \(g^\perp\).
Given \(g^\perp\), the shift \(s=\theta G/\sqrt{|\Lambda_r|}\)
has density bounded by \(\sqrt{|\Lambda_r|}/(\theta\sqrt{2\pi})\leq Cr/\theta\).
Applying~\eqref{eq:integrated-volume} with \(v+\theta g^\perp\)
in place of \(v\) and averaging over \(g^\perp\)
gives~\eqref{eq:gaussian-volume}.
\end{proof}

\Needspace{6\baselineskip}
\begin{proof}[Proof of Proposition~\ref{prop:mixing}]
For a fixed field \(h\), let \(p(h)\) be the crossing probability
in~\eqref{eq:mixing}. Any path in \(\cD_\partial\) from
\(\partial\Lambda_{6N}\) to \(\Lambda_N\) crosses the middle annulus
\(\Lambda_{2N}\setminus\Lambda_N\). By Lemma~\ref{lem:tortuosity},
the probability that some such annular crossing visits fewer than
\(L=cK^{1+\zeta}\) distinct boxes is at most \(CK^{-\zeta}\). The boxes visited by an
annular crossing form a connected set. By Lemma~\ref{lem:bad-animals}, except on an
environment event of probability \(CK^2\exp\{-cL\}\), at least half
the boxes in every such set of size at least \(L\) are good. Since
\(L=cK^{1+\zeta}\), we absorb \(K^2\) by adjusting the constant in
the exponent.

Outside this exceptional event, every crossing visiting at least
\(L\) boxes reaches at least \(L/2\) good boxes.
Summing~\eqref{eq:box-volume} over good boxes and using their
bounded overlap gives
\[
 \mu_{\Lambda_{6N},h}^{+/-}\bigl[|\cD_\partial\cap\Lambda_{3N}|\bigr]
 \geq cM^{15/8}\sum_{i:\,Q_i\ \mathrm{good}}
                 \mu_{\Lambda_{6N},h}^{+/-}(A_i)
 \geq c'M^{15/8}K^{1+\zeta}\bigl(p(h)-CK^{-\zeta}\bigr).
\]
Conditioning on the planted spins, applying
Lemma~\ref{lem:uniform-volume} with \(r=3N\) and \(v=\theta^2\sigma\),
and averaging over the spins gives
\[
 \widehat{\mathbb E}_{\Lambda,\theta}^{\xi}
 \Bigl[\mu_{\Lambda_{6N},h}^{+/-}
       \bigl[|\cD_\partial\cap\Lambda_{3N}|\bigr]\Bigr]
 \leq \frac{CN}{\theta}.
\]
Combining the two bounds and including the exceptional event
from Lemma~\ref{lem:bad-animals}, we obtain
\[
 \begin{aligned}
 \widehat{\mathbb E}_{\Lambda,\theta}^{\xi}p(h)
 &\leq CK^{-\zeta}+C\exp\{-cK^{1+\zeta}\}
       +C\frac{N/\theta}{M^{15/8}K^{1+\zeta}}\\
 &\leq CK^{-\zeta}+C\exp\{-cK^{1+\zeta}\}
       +\frac{CK^{-\zeta}}{\theta M^{7/8}}
 \leq C'K^{-\zeta},
 \end{aligned}
\]
since \(\theta M^{7/8}\geq t_0/2\) and \(t_0\) is fixed.
This proves~\eqref{eq:mixing} uniformly in the domain \(\Lambda\)
and the boundary condition \(\xi\) of the planted spins.
\end{proof}

\Needspace{6\baselineskip}
\subsection{Convergence of expected conditional variances}
\label{subsec:conditional-variance}

In Lemma~\ref{lem:ising-risk} we condition on the entire
observation \(Y\), whereas our convergence assumption concerns
only finitely many signal coordinates at a time. We first study
the expected conditional variance given the first \(m\) coordinates
of the observation. To pass to the full observation, we control
the error from the remaining coordinates uniformly as the mesh
size \(a\) tends to zero.

The estimate comes from integrating the product of two Gaussian
likelihoods. This gives the exponential of the overlap of two
independent signals, a quantity we can control even when the norm of
the signal diverges. Quastel, Ram\'irez and Vir\'ag~\cite[Proposition~52]{QRV}
use a related projection argument to prove convergence of partition
functions. We first give the argument for conditional variances and
then verify the hypotheses for the Ising magnetization field.

\begin{lemma}\label{lem:gaussian-risk}
Let \(H\) be a separable real Hilbert space with orthonormal basis
\((u_j)_{j\geq1}\), and let \(P_m\) be the orthogonal projection onto
the span of the first \(m\) basis vectors. For each \(a\), let
\((F_a,S_a)\) be a random element of \(\R\times H\), and let
\((F_a',S_a')\) be an independent copy. Suppose that the random
variables \(F_a\) are uniformly bounded. Set
\[
 C_a=\E[S_a\otimes S_a],\qquad V_a=\langle S_a,S_a'\rangle.
\]
Assume that the following conditions hold.
\begin{enumerate}[label=(\roman*)]
\item For every \(m\geq1\),
\[
 (F_a,\langle S_a,u_1\rangle,\ldots,\langle S_a,u_m\rangle)
 \Longrightarrow (F,X_1,\ldots,X_m).
\]
\item The operators \(C_a\) converge in Hilbert--Schmidt norm as \(a\to0\).
\item For some \(q>1\), \(\E\exp(qV_a)\) remains bounded as \(a\to0\).
\end{enumerate}
Let \((G_j)_{j\geq1}\) be independent standard Gaussians, independent
of the variables above. Set \(Y_a=(\langle S_a,u_j\rangle+G_j)_{j\geq1}\)
and \(Y=(X_j+G_j)_{j\geq1}\). Then
\begin{equation}\label{eq:gaussian-risk-limit}
 \mathbb E\operatorname{Var}(F_a\mid Y_a)
 \longrightarrow \mathbb E\operatorname{Var}(F\mid Y).
\end{equation}
\end{lemma}

\begin{proof}
By rescaling, we may assume that \(|F_a|\leq1\) for all \(a\).
We first compute the likelihood of \(Y_a\) with respect to the law
\(\gamma\) of the Gaussian sequence \(G=(G_j)_{j\geq1}\).
For \(v\in H\), write \(G(v)=\sum_{j\geq1}\langle v,u_j\rangle G_j\).
By the Cameron--Martin formula~\cite[Chapter~14]{Janson}, shifting
\(G_j\) by \(\langle v,u_j\rangle\) for each \(j\) gives the likelihood
\(L(v,G)=\exp\{G(v)-\tfrac12\|v\|^2\}\) relative to \(\gamma\).
For \(\gamma\)-almost every \(y\), set
\[
 Z_a(y)=\E[L(S_a,y)],\qquad
 N_a(y)=\E[F_a L(S_a,y)],
\]
where the expectations are over \((F_a,S_a)\) alone.
Then \(\Law(Y_a)(dy)=Z_a(y)\,\gamma(dy)\). Similarly,
\(\E[F_a\1_{\{Y_a\in A\}}]=\int_A N_a(y)\,\gamma(dy)\)
for every measurable \(A\). It follows that
\[
 \E[F_a\mid Y_a]=\frac{N_a(Y_a)}{Z_a(Y_a)}.
\]
To condition on \(Y_a^{(m)}=(Y_{a,1},\ldots,Y_{a,m})\), we integrate
the numerator and denominator separately over the remaining
coordinates under \(\gamma\). Write
\[
 N_{a,m}=\E_\gamma[N_a\mid G_1,\ldots,G_m],\qquad
 Z_{a,m}=\E_\gamma[Z_a\mid G_1,\ldots,G_m].
\]
Then \(\E[F_a\mid Y_a^{(m)}]=N_{a,m}(Y_a^{(m)})/Z_{a,m}(Y_a^{(m)})\).

We next estimate how much the expected conditional variance changes
when we retain only the first \(m\) coordinates of \(Y_a\). To this
end, write
\[
 V_{a,m}=\langle P_mS_a,P_mS_a'\rangle,
 \qquad D_{a,m}=\mathbb E\bigl|\exp(V_a)-\exp(V_{a,m})\bigr|.
\]
Using
\(\mathbb E_\gamma[L(s,G)L(t,G)]=\exp\{\langle s,t\rangle\}\)
and the fact that conditional expectation is an orthogonal
projection in \(L^2(\gamma)\), we obtain
\begin{align}
 \|N_a-N_{a,m}\|_{L^2(\gamma)}^2
 &=\mathbb E\bigl[F_aF_a'
       \{\exp(V_a)-\exp(V_{a,m})\}\bigr]\leq D_{a,m},
       \label{eq:risk-numerator-tail}\\
 \|Z_a-Z_{a,m}\|_{L^2(\gamma)}^2&\leq D_{a,m}.
       \label{eq:risk-density-tail}
\end{align}

The second-moment operator controls the overlap lost by projection.
Indeed, independence of \(S_a,S_a'\) gives
\[
 \mathbb E|V_a-V_{a,m}|^2
 =\|(I-P_m)C_a(I-P_m)\|_{\mathrm{HS}}^2,
\]
which, by (ii), tends to zero as \(m\to\infty\) after taking the
limit superior as \(a\to0\). Repeating the likelihood calculation
with the signal \(\sqrt q\,S_a\) and using the \(L^2(\gamma)\)
contraction of conditional expectation yields
\[
 \mathbb E\exp(qV_{a,m})\leq\mathbb E\exp(qV_a).
\]
Truncating the overlaps from above makes the exponential Lipschitz.
By (iii), the contribution above the cutoff tends to zero as the
cutoff tends to infinity, uniformly in \(m\) and all sufficiently
small \(a\). Hence
\begin{equation}\label{eq:risk-overlap-tail}
 \lim_{m\to\infty}\limsup_{a\to0}D_{a,m}=0.
\end{equation}

To turn these likelihood bounds into a variance estimate, set
\(h(n,z)=n^2/z\) for \(z>0\) and \(h(0,0)=0\). Since \(|F_a|\leq1\),
both \((N_a,Z_a)\) and \((N_{a,m},Z_{a,m})\) lie in the cone
\(z\geq|n|\). On this cone, the partial derivatives of \(h\) give
\[
 |h(n,z)-h(\widetilde n,\widetilde z)|
 \leq2|n-\widetilde n|+|z-\widetilde z|.
\]
Since \(Y_a\) has density \(Z_a\) with respect to \(\gamma\),
the second moment of \(\E[F_a\mid Y_a]\) is
\(\int (N_a/Z_a)^2 Z_a\,d\gamma=\E_\gamma h(N_a,Z_a)\).
Applying the same calculation to \(Y_a^{(m)}\) gives
\[
 \begin{aligned}
 R_a&:=\E\Var(F_a\mid Y_a)
       =\E F_a^2-\E_\gamma h(N_a,Z_a),\\
 R_{a,m}&:=\E\Var(F_a\mid Y_a^{(m)})
       =\E F_a^2-\E_\gamma h(N_{a,m},Z_{a,m}).
 \end{aligned}
\]
The bound on \(h\) and~\eqref{eq:risk-numerator-tail}--\eqref{eq:risk-density-tail}
now yield
\begin{equation}\label{eq:risk-projection-error}
 0\leq R_{a,m}-R_a\leq3D_{a,m}^{1/2},
\end{equation}
where the lower bound follows from conditioning on more observations.

It remains to study the limit of \(R_{a,m}\) as \(a\to0\) for fixed
\(m\). With respect to Lebesgue measure, the density of \(Y_a^{(m)}\)
and the corresponding signed numerator are convolutions with the
\(m\)-dimensional Gaussian density. Assumption (i) and boundedness
of the Gaussian kernel give pointwise and locally
\(L^1\) convergence. The observations are tight, and each density
dominates the absolute value of the corresponding signed numerator.
The convergence therefore holds in \(L^1\) on the whole space.
Applying the bound for \(h\) with this common reference measure and
using \(\mathbb E F_a^2\to\mathbb E F^2\) gives
\[
 R_{a,m}\longrightarrow
 \mathbb E\operatorname{Var}(F\mid Y_1,\ldots,Y_m).
\]
The right-hand side tends to \(\mathbb E\operatorname{Var}(F\mid Y)\)
by martingale convergence~\cite[Theorem~6.23]{Kallenberg}. The uniform error in
\eqref{eq:risk-overlap-tail}--\eqref{eq:risk-projection-error} gives
the same limit for \(R_a\).
\end{proof}

\begin{proof}[Proof of Lemma~\ref{lem:ising-risk}]
We apply Lemma~\ref{lem:gaussian-risk} with \(F_a=U_a\) and \(F=U\).
Take a bounded open rectangle \(D_0\) containing \(\overline D\) and
let \(H=L^2(D_0)\). Put \(S_a=s\chi_a\Phi_a\), extended by zero
outside \(D\), where \(\chi_a=\chi(x)\) on \(C_a(x)\).
Since \(\chi\) has compact support in \(D\), the supports of \(S_a\)
lie in a fixed compact subset of \(D\) for all sufficiently small \(a\).

Let \(G\) be white noise on \(D_0\), independent of the spins.
For each \(x\in D_a\), we have
\[
 a^{-1}(S_a+G)(\1_{C_a(x)})
 =sa^{7/8}\chi(x)\sigma_x+g_x,
 \qquad g_x=a^{-1}G(\1_{C_a(x)}).
\]
The \(g_x\) are independent standard Gaussian variables, so we recover
precisely the observation \(Y\) in~\eqref{eq:local-observation}.
Since \(S_a\) belongs to the span of
\(\{\1_{C_a(x)}:x\in D_a\}\), the restriction of \(S_a+G\) to the
orthogonal complement of this span is independent of \((U_a,Y)\).
Thus conditioning on \(S_a+G\) gives the same conditional variance
of \(U_a\) as conditioning on \(Y\).

To apply Lemma~\ref{lem:gaussian-risk}, it remains to verify the
following three conditions for a suitable orthonormal basis
\((u_j)_{j\geq1}\) of \(H\).
\begin{enumerate}[label=(\roman*)]
\item For every \(m\geq1\),
\[
 (U_a,\langle S_a,u_1\rangle,\ldots,\langle S_a,u_m\rangle)
 \Longrightarrow (U,s\Phi(\chi u_1),\ldots,s\Phi(\chi u_m)).
\]
\item The operators \(C_a=\E[S_a\otimes S_a]\) converge in
Hilbert--Schmidt norm as \(a\to0\).
\item For some \(q>1\), \(\E\exp\{q\langle S_a,S_a'\rangle\}\) remains
bounded as \(a\to0\), where \(S_a'\) is an independent copy of \(S_a\).
\end{enumerate}

To verify (i), we apply Gram--Schmidt to a countable family in
\(C_c^\infty(D_0)\) dense both in \(L^2(D_0)\) and in the
test-function topology. The resulting basis determines the observation
as a random distribution. For each fixed \(j\),
\[
 \langle S_a,u_j\rangle
 =s\Phi_a(\chi u_j)+O(a^{7/8}),
\]
since \(\chi_a-\chi=O(a)\) on the support of \(u_j\) and
\(|\Phi_a|\leq a^{-1/8}\). As \(\chi u_j\in C_c^\infty(D)\),
the joint convergence in (i) follows from the hypothesis of
Lemma~\ref{lem:ising-risk}. For \(U_a=f(\Gamma_a)\) and
\(U=f(\Gamma)\), it follows directly from~\eqref{eq:pure-limit}
when \(f\) is bounded and almost surely continuous at \(\Gamma\).

For (ii), recall that by~\cite[Theorem~1.2]{CHI} the kernels of
\(C_a\) converge pointwise off the diagonal. On the compact set
containing the supports of the signals, conditioning as in the
proof of Lemma~\ref{lem:correlations} bounds these kernels by
\[
 C_{s,\chi}\bigl[(|z-w|\vee a)^{-1/4}+1\bigr].
\]
The square of this bound is dominated off the diagonal by an
integrable function on \(D_0\times D_0\), since the singularity is
of order \(|z-w|^{-1/2}\). Dominated convergence gives the desired
Hilbert--Schmidt convergence.

To prove (iii), let \(\sigma,\tau\) be independent samples from
\(\mu_a^+\). Then
\[
 \langle S_a,S_a'\rangle
 =s^2a^{7/4}\sum_{x\in D_a}\chi(x)^2\sigma_x\tau_x.
\]
As in~\eqref{eq:local-likelihood}, expanding the exponential of
this overlap reduces the problem to bounding a sum of squared
spin correlations.

Choose \(\rho_0>0\) so that the \(\rho_0\)-neighbourhood of
\(\supp\chi\) lies in \(D\). Let \(I\) be a finite set of sites
where \(\chi\ne0\). Around each \(x\in I\), take a square of radius
a fixed small fraction of the minimum of \(\rho_0\) and the
distance to the other marked sites. For sites whose radii are
of order \(a\), use the trivial bound \(|\sigma_x|=1\).
The remaining squares are disjoint with no edges between them.
Conditioning on their exterior makes the spins at their centres
independent, and Lemma~\ref{lem:correlations} bounds their conditional
means uniformly in the boundary spins.

After rescaling \(a\Z^2\) to \(\Z^2\), we obtain the first bound
in~\eqref{eq:correlations} with \(\rho_0/a\) in place of the distance
to the boundary. Take a rectangle \(R\) of side lengths comparable
to \(a^{-1}\) containing the rescaled support of \(\chi\).
Since the distance to \(\partial R\) is at most \(C/a\), replacing
\(\rho_0/a\) by this distance costs at most a constant per factor.
The second bound in~\eqref{eq:correlations} now gives
\begin{equation}\label{eq:compact-correlation-sum}
 a^{7k/4}
 \sum_{\substack{I\subset\{x:\chi(x)\ne0\}\\|I|=k}}
       \mu_a^+(\sigma_I)^2
 \leq \frac{C_\chi^k}{(k!)^{3/4}}.
\end{equation}
For every fixed \(q>1\), the expansion in~\eqref{eq:local-likelihood}
and the bound in~\eqref{eq:compact-correlation-sum} give, uniformly
for all sufficiently small \(a\),
\begin{equation}\label{eq:overlap-exp}
 \E\exp\{q\langle S_a,S_a'\rangle\}
 \leq C_{q,s,\chi}\sum_{k\geq0}
              \frac{(C_\chi qs^2)^k}{(k!)^{3/4}}<\infty.
\end{equation}

In the limit, the white noise on \(D_0\setminus D\) is independent
of both \(U\) and the observation on \(D\). We may therefore restrict
the limiting observation to \(D\). Applying
Lemma~\ref{lem:gaussian-risk} gives
\[
 \widehat{\mathbb E}_a\Var_{\mu_a^{tY}}(U_a)
 =\E\Var(U_a\mid S_a+G)
 \longrightarrow \E\Var(U\mid s\chi\Phi+G),
\]
which proves~\eqref{eq:ising-risk}.
\end{proof}

\section{Random-field interfaces}
\label{sec:rfim-limit}

In Section~\ref{subsec:joint-quenched-limit}, we prove
Theorem~\ref{thm:rfim} and Corollary~\ref{cor:rfim}. The key
observation is that the reconstruction map \(R_D\) in
Theorem~\ref{thm:reconstruction} also applies to the RFIM in the
scaling limit.

In Section~\ref{sec:singularity}, we prove
Theorem~\ref{thm:outermost-singularity}. The proof relies on the
representation \(W=G+\lambda\Phi\) under the planted law and the
geometry of the \(\mathrm{CLE}_3\) carpet.

\subsection{Joint quenched limit}
\label{subsec:joint-quenched-limit}

For a realization \(\omega\) of the disorder, let
\(J_a^\omega=\Law_{\mu_a^{t\omega}}(\Phi_a,\Gamma_a)\) and denote
its field marginal by \(M_a^\omega\). By~\eqref{eq:spin-marginal},
\begin{equation}\label{eq:weighted-pure}
 \widehat{\mathbb E}_a[J_a^Y]
 =\E[\widehat Z_a(\omega)J_a^\omega]
 =\Law_{\mu_a^+}(\Phi_a,\Gamma_a)=:P_a^0.
\end{equation}
By~\eqref{eq:pure-limit}, \(P_a^0\) converges weakly to
\(P^0:=\Law(\Phi,\Gamma)\).

Let \(M_W\) denote the conditional law of \(\Phi_W\) given \(W\).
By Bowditch and Sun~\cite[Theorem~1.1 and Lemma~2.2]{BS},
\begin{equation}\label{eq:BS-limit}
 (W_a,\widehat Z_a(\omega),M_a^\omega)
 \Longrightarrow(W,Z_D(W),M_W),\qquad
 0<Z_D(W)<\infty\quad\text{almost surely}.
\end{equation}
For every fixed \(p>0\), the moments \(\E[\widehat Z_a(\omega)^p]\)
remain bounded as \(a\to0\). In particular, the weights in
\eqref{eq:weighted-pure} are uniformly integrable.

Our normalization in~\eqref{eq:normalized-partition} differs from
that in~\cite[(1.5)]{BS} by a deterministic factor. The logarithm
of the ratio of our weight to theirs is
\[
 -\frac12a^{-1/4}\left(a^2\sum_{x\in D_a}\lambda(x)^2
                  -\int_D\lambda(z)^2\,dz\right)=O(a^{3/4}).
\]
Indeed, \(D_a=D\cap a\Z^2\) by hypothesis. The union of the squares
\(C_a(x)\), \(x\in D_a\), differs from \(D\) only in a strip of
width \(O(a)\) along the piecewise \(C^1\) boundary. This strip
has area \(O(a)\), and \(\lambda\) is bounded. On squares contained
in \(D\), the bounded first derivatives of \(\lambda^2\) give a
total quadrature error of order \(O(a)\). Thus the ratio tends to one.

The result of Bowditch and Sun identifies the field marginal of any
subsequential limit of \(J_a^\omega\). To identify the joint law,
it therefore suffices to show that the interfaces can still be
recovered from the magnetization field through the same map \(R_D\).
We use the identity~\eqref{eq:weighted-pure} to establish this and
to prove tightness.

\begin{lemma}\label{lem:lifting}
Under the assumptions of Theorem~\ref{thm:rfim}, the laws of the
random probability measures \(J_a^\omega\) are tight. Every
subsequential limit \((W,Z_D(W),J)\) of
\((W_a,\widehat Z_a(\omega),J_a^\omega)\) satisfies
\begin{equation}\label{eq:weighted-limit}
 \E[Z_D(W)J]=\Law(\Phi,\Gamma).
\end{equation}
In particular, almost surely \(J\) assigns probability one to the
set \(\{(\varphi,\eta):\eta=R_D(\varphi)\}\).
\end{lemma}

\begin{proof}
We first prove tightness by truncating the partition function as
in~\cite[Section~4]{BS} and~\cite[Lemmas~4.1 and~5.2]{HPX}.
For any compact \(C\subset\cH_D\times\cX_D\) and \(b>0\),
\eqref{eq:weighted-pure} gives
\begin{equation}\label{eq:kernel-tightness}
 \E[J_a^\omega(C^c)]\leq
 \Pp\bigl(\widehat Z_a(\omega)\leq b\bigr)+b^{-1}P_a^0(C^c).
\end{equation}
By~\eqref{eq:BS-limit} and the strict positivity of \(Z_D(W)\),
we can make the first term arbitrarily small for all sufficiently
small \(a\) by taking \(b\) small. With \(b\) fixed, tightness of
\(P_a^0\) controls the second term. Thus along any sequence \(a\to0\)
the average measures \(\E[J_a^\omega]\) are tight.

Fix \(0<\alpha<1\) and choose compact sets \(C_j\) with
\(\sup_a\E[J_a^\omega(C_j^c)]\leq\alpha\,2^{-2j}\) along the sequence.
By Markov's inequality and a union bound, with probability at least
\(1-\alpha\) we have \(J_a^\omega(C_j^c)\leq2^{-j}\) for all
\(j\geq1\). These inequalities define a closed, uniformly tight set
of probability measures, which is compact by Prokhorov's
theorem~\cite[Theorem~5.1]{Billingsley}.

Now fix a subsequence along which
\((W_a,\widehat Z_a(\omega),J_a^\omega)\) converges in law to
\((W,Z_D(W),J)\). For every bounded
continuous \(f\) on \(\cH_D\times\cX_D\), uniform integrability of
\(\widehat Z_a(\omega)\) allows us to pass to the limit
in~\eqref{eq:weighted-pure}, giving
\[
 \E\left[Z_D(W)\int f\,dJ\right]
 =\lim_{a\to0}\E\left[\widehat Z_a(\omega)\int f\,dJ_a^\omega\right]
 =\int f\,dP^0.
\]
This proves~\eqref{eq:weighted-limit} as an equality of Borel
measures. Let \(A=\{(\varphi,\eta):\eta=R_D(\varphi)\}\).
By Theorem~\ref{thm:reconstruction}, \(P^0(A^c)=0\), so
\(\E[Z_D(W)J(A^c)]=0\). Since \(Z_D(W)>0\) almost surely,
\(J(A)=1\) almost surely.
\end{proof}

\begin{proof}[Proof of Theorem~\ref{thm:rfim}]
By~\eqref{eq:BS-limit} and Lemma~\ref{lem:lifting}, the triples
\((W_a,\widehat Z_a(\omega),J_a^\omega)\) are tight.
Let \((W,Z_D(W),J)\) be a subsequential limit. By continuity of
projection onto the field marginal and~\eqref{eq:BS-limit}, the field
marginal of \(J\) is \(M_W\) almost surely. Since
Lemma~\ref{lem:lifting} implies that \(J\) is supported on the graph
of \(R_D\), we have
\[
 J=(\id,R_D)_*M_W=:J_W\qquad\text{almost surely}.
\]
This identifies every subsequential limit and hence gives
\begin{equation}\label{eq:lifting-output}
 (W_a,\widehat Z_a(\omega),J_a^\omega)
 \Longrightarrow (W,Z_D(W),J_W).
\end{equation}
By construction, \(J_W\) is the conditional law of
\((\Phi_W,R_D(\Phi_W))\) given \(W\). Integrating bounded continuous
functions of the disorder, field and loops against the corresponding
kernels gives~\eqref{eq:sample-limit}.
\end{proof}

\begin{proof}[Proof of Corollary~\ref{cor:rfim}]
By~\eqref{eq:weighted-limit} and~\eqref{eq:lifting-output},
\begin{equation}\label{eq:lifting-equivalence}
 \Law(\Phi,\Gamma)=\int Z_D(W)J_W\,\gamma_D(dW),\qquad
 \Law(\Phi_W,\Gamma_W)=\int J_W\,\gamma_D(dW).
\end{equation}
Since \(0<Z_D(W)<\infty\) almost surely, these two measures are
equivalent. This proves the first assertion of~\eqref{eq:annealed}.
Applying \((\varphi,\eta)\mapsto\Out(\eta)\) gives the second.
For the field marginal alone, the same equivalence follows from
the weighted identity in the proof of~\cite[Theorem~1.2]{BS} and
the positivity of the partition function~\cite[Lemma~2.2]{BS}.

Both reconstruction identities hold under the pure law, hence also
under \(J_W\) for \(\gamma_D\)-almost every \(W\).

By~\cite[Theorem~1.2]{BS}, \(M_W\perp\Law(\Phi)\) for
\(\gamma_D\)-almost every \(W\). The reconstruction identities give
\((F_D)_*\nu_W=M_W\) and \((F_D)_*\Law(\Gamma)=\Law(\Phi)\). The
inverse image under \(F_D\) of a separating set for the two field
laws thus gives \(\nu_W\perp\Law(\Gamma)\).

It remains to prove convergence of the quenched laws of the outermost
loops. Under the pure law, the convergence in~\eqref{eq:pure-limit}
extends to
\[
 (\Phi_a,\Gamma_a,O_a)\Longrightarrow(\Phi,\Gamma,\Out(\Gamma)).
\]
Indeed, to decide whether a loop of diameter above a fixed threshold
is enclosed, one need only consider loops at least as large. There
are almost surely only finitely many such loops in the limit.
For matched loops, enclosure is stable by disjointness and the
winding-number argument in Section~\ref{subsec:reconstruction-proof}.
Letting the threshold tend to zero gives the joint convergence.

We can now repeat the proof of Lemma~\ref{lem:lifting} with
\((\Gamma_a,O_a)\) in place of \(\Gamma_a\). The pure limit is
supported on the graph of
\(\varphi\mapsto(R_D(\varphi),\Out(R_D(\varphi)))\).
As in the proof of Theorem~\ref{thm:rfim}, the field marginal
\(M_W\) determines the joint quenched limit. Projecting onto the
outermost loops gives
\[
 (W_a,\nu_{a,\mathrm{out}}^\omega)
 \Longrightarrow (W,\nu_{W,\mathrm{out}}).\qedhere
\]
\end{proof}

\subsection{Quenched singularity}
\label{sec:singularity}

Under the planted law, the disorder is given by \(W=G+\lambda\Phi\),
where \((\Phi,\Gamma)\) has the pure law \(P^0\) and \(G\) is
independent white noise with law \(\gamma_D\). We will use the
outermost loops \(O\) to choose smooth test functions \(f_n=f_n(O)\)
such that, conditional on \(O\), the mean of \(W(f_n)\) tends to
\(-\infty\) while its variance stays bounded.

We first show that the change of measure in~\eqref{eq:normalized-partition}
passes to the scaling limit. This will allow us to transfer almost sure
statements from the planted law to the RFIM.

\begin{lemma}\label{lem:continuum-plant}
Let \(\widehat{\mathbb Q}\) and \(\mathbb Q\) denote the planted law
and the RFIM law, respectively, given by
\[
 \widehat{\mathbb Q}=\Law(G+\lambda\Phi,\Phi,\Gamma),\qquad
 \mathbb Q(dW,d\varphi,d\eta)=\gamma_D(dW)J_W(d\varphi,d\eta).
\]
The change of measure is given by
\begin{equation}\label{eq:continuum-plant}
 d\widehat{\mathbb Q}=Z_D(W)\,d\mathbb Q,\qquad
 \widehat{\mathbb Q}\sim\mathbb Q.
\end{equation}
\end{lemma}

Given the outermost loops, the spins inside each loop have minus
boundary conditions. In the interior \(U_\ell=\Int\ell\) of a loop
\(\ell\), the critical Ising one-point function is therefore
\(-c_*\CR(U_\ell,z)^{-1/8}\) by spin flip and~\cite[Theorem~1.2]{CHI},
where \(c_*>0\) depends on the normalization of the magnetization
field. Since \(W=G+\lambda\Phi\), this gives an explicit formula
for the conditional mean of the disorder in the loop interiors.

For a realization \(o\) of the outermost loops, write
\begin{equation}\label{eq:interior-profile}
 \begin{gathered}
 U(o)=\bigcup_{\ell\in o}U_\ell,\qquad K(o)=D\setminus U(o),\\
 m_o(z)=c_*\lambda(z)\CR(U_\ell,z)^{-1/8}\quad(z\in U_\ell),
 \qquad m_o(z)=0\quad(z\notin U(o)).
 \end{gathered}
\end{equation}
The set \(K(o)\) is the CLE carpet.

\begin{lemma}\label{lem:local-moments}
Fix \(f\in C_c^\infty(D)\). On \(\{\supp f\Subset U(O)\}\), we have
almost surely
\begin{equation}\label{eq:local-moments}
 \mathbb E_{\widehat{\mathbb Q}}[W(f)\mid O]=-\int_{U(O)}m_O f,\qquad
 \Var_{\widehat{\mathbb Q}}(W(f)\mid O)\leq C_{D,\lambda}\|f\|_2^2.
\end{equation}
These estimates hold simultaneously for any prescribed countable
family of test functions.
\end{lemma}

By Lemma~\ref{lem:local-moments}, the conditional variance of \(W(f)\)
is uniformly bounded for test functions supported in the loop
interiors with \(\|f\|_2=1\). To make the conditional mean arbitrarily
negative, it suffices to show that \(m_O\) is not square-integrable.
This follows from the Hausdorff dimension of the \(\mathrm{CLE}_3\)
carpet.

\begin{lemma}\label{lem:infinite-profile}
For \(O\) with the non-nested \(\mathrm{CLE}_3\) law,
\[
 \int_{U(O)}m_O(z)^2\,dz=\infty\qquad\text{almost surely}.
\]
\end{lemma}

\begin{proof}[Proof of Theorem~\ref{thm:outermost-singularity}]
We first choose the test functions from a fixed countable family
so that we can apply Lemma~\ref{lem:local-moments} simultaneously
to all of them. For each finite union \(V\Subset D\) of balls with
rational centres and radii, choose a countable family of nonnegative
functions in \(C_c^\infty(V)\) of \(L^2\) norm one, dense among all
nonnegative functions of norm one in \(L^2(V)\). Enumerate the union
of these families as \((g_j)_{j\geq1}\).

Fix \(o\) such that \(\int_{U(o)}m_o^2=\infty\), as in
Lemma~\ref{lem:infinite-profile}. By exhausting \(U(o)\) with sets
\(V\) as above, we can make \(\|m_o\|_{L^2(V)}\) arbitrarily large
while keeping \(V\Subset U(o)\). Since \(m_o\) is locally square-integrable
in \(U(o)\), we can approximate \(m_o/\|m_o\|_{L^2(V)}\) in \(L^2(V)\)
by functions \(g_j\) supported in \(V\). The corresponding integrals
\(\int_V m_o g_j\) then approach \(\|m_o\|_{L^2(V)}\).

For each \(n\geq1\), let \(f_n(o)\) be the first \(g_j\) such that
\[
 \supp g_j\Subset U(o),\qquad \int_{U(o)}m_o g_j\geq 2^n.
\]
This choice is measurable. Indeed, the loop interiors are measurable
by enumeration of the loops and winding numbers, and the conformal
radii are measurable by rooted Carath\'eodory convergence%
~\cite[Proposition~3.4(2) and Lemma~A.3]{CGS}. We set \(U(o)=\varnothing\)
and \(m_o=0\) outside the Borel set of non-nested disjoint simple loop
collections.

We normalize the observation by its conditional mean under the planted law. Set
\[
 b_n(o)=\int_{U(o)}m_o f_n(o),\qquad
 X_n(W,o)=-\frac{W(f_n(o))}{b_n(o)},
\]
and set \(X_n(W,o)=0\) if no such \(g_j\) exists. By
Lemma~\ref{lem:infinite-profile}, the choice succeeds for all \(n\)
almost surely under the pure law of \(O\).

Under the planted law, Lemma~\ref{lem:local-moments} gives
\[
 \E_{\widehat{\mathbb Q}}[X_n(W,O)\mid O]=1,\qquad
 \Var_{\widehat{\mathbb Q}}(X_n(W,O)\mid O)
 \leq C_{D,\lambda}4^{-n}.
\]
Indeed, we may apply~\eqref{eq:local-moments} on each event
\(\{f_n(O)=g_j\}\). Under \(\gamma_D\otimes\Law(O)\), conditional
on \(O\), the variable \(W(f_n(O))\) is standard Gaussian. Hence
\(X_n(W,O)\) has conditional mean zero and conditional variance at
most \(4^{-n}\). Chebyshev's inequality and the Borel--Cantelli
lemma now give
\[
 X_n(W,O)\longrightarrow
 \begin{cases}
  1 & \widehat{\mathbb Q}\text{-almost surely},\\
  0 & \gamma_D\otimes\Law(O)\text{-almost surely}.
 \end{cases}
\]

Let \(A=\{(W,o):X_n(W,o)\to1\}\). By
Lemma~\ref{lem:continuum-plant}, \(A\) also has full measure under
the RFIM law of the disorder and the outermost loops. Taking
sections \(A_W=\{o:(W,o)\in A\}\) and applying Fubini's theorem,
we obtain, for \(\gamma_D\)-almost every \(W\),
\[
 \nu_{W,\mathrm{out}}(A_W)=1,\qquad \Law(O)(A_W)=0.
\]
Thus \(\nu_{W,\mathrm{out}}\perp\Law(O)\). By
Corollary~\ref{cor:rfim}, every subsequential limit \((W,K)\) in
Theorem~\ref{thm:outermost-singularity} has the law of
\((W,\nu_{W,\mathrm{out}})\), which proves the theorem.
\end{proof}

Pulling \(A\) back by \(\Out\circ R_D\) also gives
\(M_W\perp\Law(\Phi)\), as in~\cite{BS}.

We now prove Lemmas~\ref{lem:continuum-plant}--\ref{lem:infinite-profile}.

\begin{proof}[Proof of Lemma~\ref{lem:continuum-plant}]
Let \(\lambda_a\) equal \(\lambda(x)\) on \(C_a(x)\) for \(x\in D_a\)
and vanish elsewhere. With the disorder normalization \(a^{-1}\),
the planted observation in~\eqref{eq:planted-observation} is exactly
\(G_a+\lambda_a\Phi_a\), where \(G_a\) is independent of the spins.
Indeed, \(a^{-1}t_x\sigma_x=a^{-1/8}\lambda(x)\sigma_x\).
Since \(\lambda\) is \(C_b^1\), replacing \(\lambda_a\) by \(\lambda\)
in the product costs \(O(a^{7/8})\) in the local supremum norm.
Multiplication by \(\lambda\) is continuous from \(\cH_D\) to \(\cW_D\).
Pure joint convergence and white-noise convergence now identify the
limiting planted triple as \((G+\lambda\Phi,\Phi,\Gamma)\).

To identify its density, test the finite-volume change of measure
against a bounded continuous function of the triple. Its planted
expectation is its RFIM expectation weighted by \(\widehat Z_a(\omega)\).
The convergence in~\eqref{eq:lifting-output} and uniform integrability
pass this identity to the limit. The strict positivity and finiteness
of \(Z_D(W)\) give equivalence.
\end{proof}

\begin{proof}[Proof of Lemma~\ref{lem:local-moments}]
We first work with the magnetization field. Reveal the first layer
progressively along increasing smooth grids \(\eta_n\) whose mesh
tends to zero, using~\cite[Section~6.2]{CGS} with the square-lattice
convention of Section~\ref{subsec:pure-inputs}. Let \(O(\eta_n)\)
be the first-layer loops meeting \(\eta_n\), and put
\[
 \mathcal A_n=\sigma(O(\eta_n)),\qquad
 H_n(\psi)=\mathbb E_{\widehat{\mathbb Q}}[\Phi(\psi)\mid\mathcal A_n].
\]
The exploration leaves the interiors of the discovered loops
unexplored, and \(\bigvee_n\mathcal A_n=\sigma(O)\).

Fix \(\psi\in C_c^\infty(D)\). On \(\{\supp\psi\Subset U(O)\}\),
its support stays a positive distance from the carpet. It therefore
meets only finitely many interiors. For all sufficiently large \(n\),
the grid has discovered the boundary of each of these interiors.
Applying~\cite[Theorems~6.2--6.3]{CGS} with minus boundary
conditions gives
\begin{equation}\label{eq:first-layer-mean}
 H_n(\psi)=-c_*\sum_{\ell\in O}
       \int_{U_\ell}\psi(z)\CR(U_\ell,z)^{-1/8}\,dz.
\end{equation}
Martingale convergence
\cite[Theorem~6.23]{Kallenberg} identifies the
conditional mean given \(O\).

For the variance, fix the grid and work on the lattice. Given the
explored loops and the grid, the revealed collars and probed plus
spins are fixed. The remaining components carry independent Ising
measures with constant boundary conditions.
In any one component \(V_a\), FKG gives
nonnegative covariances. By~\cite[Corollary~1.3]{DSS} and domain
monotonicity, the covariance is at most the full-plane two-point
function. For a uniform bound on that function, condition
on the full-plane spins outside two separated boxes centered at
\(x\) and \(y\), of radius comparable to \(|x-y|\). The spins in
the two boxes are conditionally independent, and each central spin
has absolute conditional mean at most the plus-boundary one-point function.
By~\cite[Theorem~1.2]{CHI}, each factor is bounded by
\(C(1+|x-y|/a)^{-1/8}\), using the trivial bound for separations of
order \(a\). We obtain
\begin{equation}\label{eq:component-covariance}
 0\leq\operatorname{Cov}^{\pm}_{V_a,0}(\sigma_x,\sigma_y)
 \leq C(1+|x-y|/a)^{-1/4}.
\end{equation}
The quadratic form for the conditional variance has one block per
component. In each block the covariance row sums are at most
\(Ca^{-7/4}\), and the coefficients of \(\Phi_a(\psi)\) satisfy
\[
 \sum_x \left(a^{-1/8}\int_{C_a(x)}\psi(z)\,dz\right)^2
 \leq a^{7/4}\|\psi\|_2^2.
\]
Schur's test therefore gives
\begin{equation}\label{eq:grid-variance}
 \Var_{\mu_a^+}(\Phi_a(\psi)\mid O_a(\eta_n))\leq C_D\|\psi\|_2^2.
\end{equation}

For fixed \(n\), \eqref{eq:pure-limit} gives joint convergence of the
field and the full loop ensemble. By~\cite[Theorem~6.2]{CGS}, applied
as in Section~\ref{subsec:pure-inputs}, the conditional mean converges
jointly with the loop ensemble. Since both \(\Phi=F_D(\Gamma)\)
and \(H_n(\psi)\) are measurable functions of \(\Gamma\), these two
limits determine the joint law of all three variables. The same grid
exploration gives joint convergence with the explored loops \(O(\eta_n)\).

Test~\eqref{eq:grid-variance}
against a bounded nonnegative continuous function of the explored
loops and use Fatou's lemma for the squared centered field pairing.
A monotone-class argument gives the same variance bound conditional
on \(\mathcal A_n\), as in~\cite[(6.4)]{CGS}. Since
\(\Phi(\psi)\in L^2\), the conditional variances converge almost
surely as \(n\to\infty\), by applying martingale convergence
\cite[Theorem~6.23]{Kallenberg} to
\(\Phi(\psi)\) and \(\Phi(\psi)^2\). This bounds the variance
conditional on \(O\).

To take \(\psi=\lambda f\), approximate \(\lambda f\) by smooth
functions with supports in \(\supp f\), by smoothing \(\lambda\)
locally and multiplying by \(f\). The field regularity
\(\alpha_\Phi>-1\) permits pairing with \(\lambda f\).
Applying~\eqref{eq:component-covariance} in \(D_a\) and using
the local boundedness of the pure mean gives convergence of these
pairings in \(L^2\). Passing
along a subsequence gives convergence of their first and second
conditional moments almost surely. On \(\{\supp f\Subset U(O)\}\)
the deterministic integrals in~\eqref{eq:first-layer-mean} converge
as well. Finally, \(W(f)=G(f)+\Phi(\lambda f)\), and \(G(f)\) is
independent of \((\Phi,O)\), centered and of variance \(\|f\|_2^2\).
This gives~\eqref{eq:local-moments}. A countable intersection of
full-measure events gives the simultaneous version.
\end{proof}

\begin{proof}[Proof of Lemma~\ref{lem:infinite-profile}]
By~\cite[Theorem~2]{SSW} and~\cite[Proposition~11 and Section~4.5]{NW},
the carpet
\(K=K(O)\) has zero area and
\begin{equation}\label{eq:carpet-dimension}
 \dim_{\mathrm H}K
 =\left.\left(2-\frac{(8-\kappa)(3\kappa-8)}{32\kappa}\right)
   \right|_{\kappa=3}
 =\frac{187}{96}>\frac74.
\end{equation}
Koebe's one-quarter theorem~\cite[Section~2.3]{CGS}
and \(\inf_D\lambda>0\) give
\[
 m_O(z)^2\geq c\,\dist(z,K)^{-1/4},\qquad z\in U(O).
\]
Thus a finite integral of \(m_O^2\) would bound the area of each
thin neighbourhood of the carpet.

To make this precise, suppose \(I:=\int_{U(O)}m_O^2<\infty\).
For \(r>0\), set \(K_r=K\cap\{z:\dist(z,D^c)\geq r\}\).
When \(u<r/2\), the \(u\)-neighbourhood of \(K_r\) lies in \(D\),
and outside the null set \(K\) the integrand is at least
\(cu^{-1/4}\) there. This neighbourhood therefore has area at most
\(CIu^{1/4}\). Every square of mesh \(u\) meeting \(K_r\) lies in
its \(\sqrt{2}u\)-neighbourhood, so at most \(CIu^{-7/4}\) such
squares are needed. Hence \(\dim_{\mathrm H}K_r\leq7/4\).
The sets \(K_r\) exhaust \(K\) as \(r\downarrow0\), contradicting
\eqref{eq:carpet-dimension}.
\end{proof}

\end{document}